\documentclass[hidelinks,onefignum,onetabnum]{siamart251216}

\usepackage{lipsum}
\usepackage{amsfonts}
\usepackage{graphicx}
\usepackage{epstopdf}
\usepackage{anyfontsize} %
\usepackage{subfiles}
\usepackage{colortbl}   
\usepackage{xcolor}     
\usepackage{steinmetz}
\usepackage{subcaption}
\usepackage{enumitem}
\usepackage{algorithm}     
\usepackage{algpseudocode} 
\algtext*{EndFor} 

\definecolor{i6blue}{cmyk}{1,0.305,0,0.06}
\definecolor{i6bluedark}{rgb}{0.0156,0.2578,0.5625}
\definecolor{i6colorscheme1}{HTML}{FFCC33}  
\definecolor{i6colorblockbg}{HTML}{7A0019}
\definecolor{i6colorblockfg}{HTML}{FFFFFF}
\definecolor{i6colorscheme2}{HTML}{7A0019}  
\definecolor{i6colorscheme3}{HTML}{FFFFFF}  
\definecolor{i6colorscheme4}{HTML}{000000}
\definecolor{i6colorschemeHeadline}{HTML}{7A0019}  
\definecolor{i6colorschemeFootline}{HTML}{7A0019}  

\definecolor{umnDarkYellow}{HTML}{683D00}
\definecolor{umnLightYellow}{HTML}{D98913}
\definecolor{umnDarkGreen}{HTML}{3B3910}
\definecolor{umnLightGreen}{HTML}{726E20}
\definecolor{umnDarkBlue}{HTML}{001F27}
\definecolor{umnLightBlue}{HTML}{003D4C}
\definecolor{umnMaroon}{HTML}{7A0019}
\definecolor{umnYellow}{HTML}{D98913}
\definecolor{umnDYellow1}{HTML}{FFC000}
\definecolor{umnGreen}{HTML}{1B9921}
\definecolor{Green}{HTML}{008F00}
\definecolor{LLNL_dark_blue}{rgb}{0.2157,0.3765,0.5725}

\usepackage{color} 

\definecolor{hellgelb}{rgb}{1,1,0.85}
\definecolor{colKeys}{rgb}{0,0,1}
\definecolor{colIdentifier}{rgb}{0,0,0}
\definecolor{colComments}{rgb}{1,0,0}
\definecolor{colString}{rgb}{0,0.5,0}

\usepackage{listings}
\def\diag{\mbox{diag}}

\providecommand{\norm}[1]{\lVert#1\rVert}

\providecommand{\normb}[1]{\left\Vert #1 \right\Vert}

\newcommand{\eq}[1]{\begin{equation}\label{#1}}
\newcommand{\en}{\end{equation}}
\providecommand{\crmat}[1]{\left[ #1 \right]_\times}

\def\RR{\mathbb{R}}

\def\inv{^{-1}}
\def\invt{^{-\mathsf{T}}}
\def\trans{^{\mathsf{T}}}

\def\P0{\phantom{0}}

\providecommand{\norm}[1]{\lVert#1\rVert}

\definecolor{light-gray}{gray}{0.9}

\newcommand{\range}[1]{\mathcal{R}(#1)}
\newcommand{\nullspace}[1]{\mathcal{N}(#1)}

\usepackage{xspace}
\usepackage{placeins}

\mathchardef\mhyphen="2D

\graphicspath{{./images/}}

\ifpdf
  \DeclareGraphicsExtensions{.eps,.pdf,.png,.jpg}
\else
  \DeclareGraphicsExtensions{.eps}
\fi

\newsiamremark{remark}{Remark}
\newsiamremark{hypothesis}{Hypothesis}
\crefname{hypothesis}{Hypothesis}{Hypotheses}
\newsiamthm{claim}{Claim}
\newsiamremark{fact}{Fact}
\crefname{fact}{Fact}{Facts}

\headers{Preconditioned Krylov Methods for Bundle Adjustment}{S. Fukuoka and R. P. Li}

\title{Preconditioned Krylov Subspace Methods for Least-Squares Problems in Bundle Adjustment}

\author{%
Saaya Fukuoka\thanks{Department of Mathematics,
University of California, San Diego,
La Jolla, CA 92093, USA
(\texttt{\email{sfukuoka@ucsd.edu}}).}
\and
Rui Peng Li\thanks{Center for Applied Scientific Computing,
Lawrence Livermore National Laboratory,
P. O. Box 808, L-561, Livermore, CA 94551, USA
(\texttt{\email{li50@llnl.gov}}).
This work was performed under the  auspices of the U.S. Department
of Energy by Lawrence Livermore National Laboratory under
Contract DE-AC52-07NA27344 (LLNL-JRNL-).
The United States Government retains, and the publisher,
by accepting the article for publication, acknowledges that the United States Government
retains a non-exclusive, paid-up, irrevocable, world-wide license to publish
or reproduce the published form of this manuscript, or allow others to do so,
for United States Government purposes.
}
}

\usepackage{amsopn}

\ifpdf
\hypersetup{
  pdftitle={Preconditioned Krylov Subspace Methods for Least-Squares Problems in Bundle Adjustment},
  pdfauthor={S. Fukuoka and R. P. Li}
}
\fi

\begin{document}

\maketitle

\begin{abstract}
Bundle adjustment is a nonlinear least-squares problem for jointly refining
camera parameters and 3D point coordinates from observations in multiple images.
We develop preconditioned Krylov methods for the sparse linear
least-squares subproblems arising in its iterative solution.
Structured QR factorization eliminates point variables, yielding
a reduced least-squares problem involving only camera variables.
Block-Jacobi preconditioning is augmented with a coarse space
constructed from the seven geometric gauge directions.
We study both an explicit deflation correction
and a deflated CGNR (DCGNR) formulation.
Experiments on all 98 problems
in the BAL collection compare the methods at a common normal-residual
tolerance. Gauge deflation reduces iterations and measured total linear-solver time
throughout four dataset families, while larger Ladybug problems exhibit
mixed gains.
Compared with explicit deflation, DCGNR generally requires similar numbers of iterations and less setup time.
The results support gauge-based coarse-space
construction and motivate local enrichment for future multilevel methods.

\end{abstract}




\section{Introduction}
Structure from Motion (SfM) is a technique for reconstructing the 3D structure of a scene and estimating the positions and orientations of cameras using corresponding feature points across multiple images. Bundle adjustment (BA) is a central optimization problem in SfM. It jointly refines the 3D point coordinates and camera parameters by minimizing the discrepancy between the observed image coordinates and those predicted by the estimated scene and camera model. Since the accuracy of the final 3D reconstruction strongly depends on the solution of BA, solving BA efficiently and reliably is important for large-scale reconstruction problems.

BA is generally formulated as a nonlinear least-squares (LS) problem. Methods such as Gauss--Newton (GN), Levenberg--Marquardt (LM), and trust-region methods solve this nonlinear problem by constructing and solving a local linear LS problem at each iteration. In large-scale BA, solving these linear problems often accounts for most of the computational time and memory required by BA.
The Jacobian matrix arising from BA has a characteristic block-sparse structure because each reprojection residual depends only on one camera and one 3D point. Classical BA solvers exploit this structure by eliminating the variables associated with the 3D points and constructing a reduced system involving only the camera variables. This reduced system is typically expressed using the Schur complement and solved using a sparse direct method such as Cholesky factorization. However, as the problem size increases, forming and factorizing the Schur complement can introduce substantial fill-in, leading to increased computational cost and memory usage.
Agarwal et al.~\cite{1888028.1888032} demonstrated the effectiveness of
iterative reduced solvers for large-scale BA. Their inexact
LM method applies conjugate gradients (CG) to the
Schur-complement system using implicit matrix-vector products and
preconditioners such as block-Jacobi. Their experiments showed that
preconditioned CG can outperform sparse Cholesky factorization on large
problems while using less memory.

Two numerical issues remain important. Normal-equation formulations
square
the condition number on the nonsingular subspace, and explicitly assembling
normal matrices can magnify roundoff effects. CGNR, also known as CGLS,
computes directly with the LS matrix and its transpose without assembling
the normal matrix~\cite{saad-linear,LSQR}; it remains mathematically
equivalent to CG on the normal equations. In addition, an unconstrained,
connected, nondegenerate BA problem has seven gauge freedoms:
global translation, rotation, and scale. These produce a null space in the
Jacobian and GN matrix~\cite{triggs2000bundle,kanatani2001gauges}.
Weak damping removes the singularity but can leave the gauge directions as low-energy modes, limiting the benefit of block-Jacobi preconditioning.

Deflation treats selected modes through a coarse correction or projection.
Katyan et al.~\cite{9093265} combined a block-Jacobi smoother with an
eigenvector-based two-grid preconditioner for the full BA linear system.
Their results showed improved convergence, but constructing the coarse
space requires numerical eigenvector computations. The geometric gauge
directions offer an alternative coarse space that can be constructed
analytically and incorporated into a reduced LS solver.

We combine structured QR-based point elimination with preconditioning and gauge-based deflation. The main contributions are as follows.
\begin{enumerate}[leftmargin=1.25em]
\item
We derive a reduced LS formulation for damped and undamped BA linear subproblems by eliminating the point variables. We establish that the normal equations of this reduced problem coincide with the Schur-complement system obtained from the original normal equations. We also give a formula for recovering the eliminated point variables from the reduced solution.
\item
We develop efficient procedures for computing the QR factors and the block diagonal of the Schur complement by exploiting the block structure of the BA Jacobian. Independent point-block factorizations preserve sparsity, and the camera diagonal blocks are accumulated directly from local Jacobian and QR blocks. These procedures avoid forming the Schur complement and large intermediate matrix products, reducing the work and storage required to set up the reduced system and the preconditioner.
\item
We derive the seven gauge vectors analytically and use their camera components to construct a coarse space for the reduced system. We establish their connection to reduced low-energy modes and derive a residual relation that measures how approximate invariance affects the explicit deflation correction. Numerical eigenvector computations are not required.
\item We develop two gauge treatments within the reduced CGNR framework:
an explicit low-rank correction to block-Jacobi preconditioning and a
preconditioned deflated CGNR (DCGNR) formulation.
Both approaches apply the
preconditioner directly without requiring a split factorization.

\item
We compare reduced block-Jacobi CGNR with explicit deflation and DCGNR on all 98 BAL problems, using the same saved linear systems and a common normal-residual tolerance.
Both deflation methods significantly reduce iterations and measured total time
throughout Trafalgar, Dubrovnik, Venice, and Final, while larger Ladybug
problems show mixed gains. These results document the benefits and limits
of the global gauge space and motivate local or adaptive enrichment for
future multilevel methods.
\end{enumerate}

The remainder of this paper is organized as follows:
Section~\ref{sec:BA} formulates BA problems,
and Section~\ref{sec:GN_LM_TRF} reviews the nonlinear optimization
methods. Section~\ref{sec:iter_ls} develops the reduced LS formulation and CGNR solver;
Section~\ref{sec:prec} presents block-Jacobi preconditioning, gauge mode computation, and deflation.
Sections~\ref{sec:impl} and \ref{sec:experiment} describe the implementation and experiments, respectively,
and Section~\ref{sec:conclusion} concludes. The appendices provide supporting derivations
and computational procedures.


\section{BA Problems}
\label{sec:BA}
BA is an optimization problem of jointly estimating the 3D scene structure and the camera parameters from multiple images of the same scene. Given a set of feature observations across different viewpoints, BA refines both the 3D point coordinates and the camera poses (and, when applicable, intrinsic calibration parameters) by minimizing the discrepancy between the observed image measurements and the projections predicted by the estimated scene and camera model.

\subsection{The Pinhole Camera Model}
Denote by $p_j \in \RR^{3}$ the 3D coordinates of point $j$ in the world,
$R_i \in \mathrm{SO}(3)$ the rotation matrix of camera $i$,
$t_i \in \RR^{3}$ the translation vector of camera $i$,
$f_i \in \RR$ the focal length of camera $i$, and
$k_i^1, k_i^2 \in \RR$ the radial distortion parameters of camera $i$.
For a point $j$ observed by camera $i$, the \emph{reprojection} is computed as follows:
\begin{align}
u_{ij} &= R_i p_j + t_i\ ,
\quad
u_{ij} =
(u_x, u_y, u_z)\trans, \\
\label{eq:vij}
v_{ij} &=
-(u_x/u_z,  u_y/u_z)\trans, \\
\label{eq:reprojection}
q_{ij} &=
f_i
\left(
1+k_i^1\norm{v_{ij}}^2
+k_i^2\norm{v_{ij}}^4
\right)v_{ij}.
\end{align}
The resulting vector $q_{ij} \in \RR^2$ contains the predicted image
coordinates of point $j$ as observed by camera $i$.
This reprojection model corresponds to a pinhole camera with radial
distortion~\cite{szeliski2022computer}.
The camera rotation $R_i$ is typically represented by the 3D
axis-angle rotation vector $\omega_i \in \RR^{3}$ such that
$R_i =
\exp\left(\crmat{\omega_i}\right)$,
where $\exp(\cdot)$ denotes the matrix exponential and
$\crmat{\omega_i}$ is the skew-symmetric cross-product matrix satisfying
\begin{equation}
\crmat{\omega_i}v=\omega_i\times v, \qquad v\in\RR^3 .
\end{equation}
Further details on this rotation parameterization are given in
Appendix~\ref{app:rotation_parameterization}.
The rotation vector, translation vector, focal length, and radial distortion
parameters are collected into the camera parameter vector
$c_i \in \RR^9$, defined by
$
c_i\trans =
[
\omega_i\trans,
t_i\trans,
f_i,
k_i^1,
k_i^2
]
$.

\subsection{Nonlinear Least-Squares Formulation}
Let $\hat q_{ij}$ and $q_{ij}$ denote the observed image coordinates of point $j$ in camera $i$ and the reprojected coordinates given by \eqref{eq:reprojection},
respectively.
The reprojection residual associated with this observation is
$r_{ij} = q_{ij} - \hat q_{ij} \in \RR^2$.
Let $\Omega$ denote the set of observed camera-point pairs,
$\{(i,j)\}$ where point $j$ is observed by camera $i$.
BA seeks camera parameters $\mathcal{C}=\{c_i\}$ and 3D point coordinates $\mathcal{P}=\{p_j\}$ that minimize the total reprojection error, i.e.,
\begin{equation}
\min_{\mathcal{C}, \mathcal{P}}  \frac{1}{2}\sum_{(i,j)\in {\Omega}}
\norm{r_{ij}(c_i, p_j)}^2.
\label{eq:ba_nls}
\end{equation}
We denote by $n_o = |\Omega|$ the total number of observations, and by
$n_c=|\mathcal C|$ and $n_p=|\mathcal P|$ the number of cameras and 3D points, respectively.
More concisely, we rewrite \eqref{eq:ba_nls} as
$\min_x \frac{1}{2}\norm{r(x)}^2$,
where
the residuals $r_{ij}$ for all $(i,j)\in\Omega$
are stacked into $r(x) \in \RR^{2n_o}$, and $x$ collects all camera and point parameters in the order
\begin{equation}
x\trans =
(c_1\trans, \ldots, c_{n_c}\trans, \
 p_1\trans, \ldots, p_{n_p}\trans)
\in \RR^{9n_c+3n_p}.
\label{eq:ba_variables}
\end{equation}
The objective in~\eqref{eq:ba_nls} is a nonlinear least-squares~(LS) problem due to the nonlinear dependence of the reprojection function on the camera and point parameters.

%
\section{Gauss--Newton, Levenberg--Marquardt and Trust-Region Methods}
\label{sec:GN_LM_TRF}
At a current iterate $x_k$, the residual is linearized as
$    r(x_k+\Delta x)
    \approx r(x_k)+J(x_k)\Delta x$,
where $J(x_k)\in\RR^{2n_o\times(9n_c+3n_p)}$ is the
Jacobian. Writing $r=r(x_k)$ and $J=J(x_k)$, the GN step solves the linear LS problem
\begin{equation}
\label{eq:gn_ls}
    \min_{\Delta x}\frac{1}{2}\norm{J\Delta x+r}^2.
\end{equation}
The corresponding normal equations are $H\Delta x=-g$, where
$g=J\trans r$ is the objective gradient and $H=J\trans J$
is the GN approximation to the Hessian.
Since the linearized model is only locally accurate, the GN step
may be too large to produce a reliable decrease in the nonlinear
objective. The Levenberg--Marquardt (LM) method improves robustness
through damping,
$(H+\lambda D)\Delta x=-g$,
where $\lambda\geq0$ and $D$ is a positive diagonal matrix.
Common choices are $D=I$ and $D=\diag(H)$.
The damping parameter is typically increased after unsuccessful
trial steps and decreased after sufficiently successful ones,
causing the method to approach GN.
LM implementations may try several damping parameters at the same
linearization point, leading to multiple linear LS problems with the same
Jacobian but different damping parameters.

In this work, we use the trust-region reflective (TRF)
method \cite{doi:10.1137/S1064827595289108}.
An approximate, possibly regularized, GN direction and the scaled
gradient span a 2-D subspace in which the trust-region
subproblem is solved to obtain the trial step $\Delta x$.
The step is accepted if it decreases the nonlinear objective, and
the trust-region radius is updated using the ratio of actual to
predicted reduction.
For BA, computing the GN directions requires large, sparse linear
LS solves, whose cost can dominate the nonlinear optimization.
Efficient iterative LS solvers and preconditioners are therefore
central to the overall performance and are the focus of this work.



\section{Iterative Solvers for Linear Least-Squares Problems}
\label{sec:iter_ls}
In this section, we consider preconditioned iterative methods for
linear LS problems of the form
\begin{equation}
\min_{y}
\normb{
\begin{bmatrix}
J \\
\sqrt{\lambda}\,D^{1/2}
\end{bmatrix} y
+
\begin{bmatrix}
r \\
0
\end{bmatrix}
}_2,
\label{eq:linear_ls}
\end{equation}
where $J\in\RR^{m\times n}$ with $m>n$, $y=\Delta x$, $\lambda\geq 0$ is the
damping parameter, $D\in\RR^{n\times n}$ is a positive diagonal
matrix, and $r\in\RR^m$.
For the GN step \eqref{eq:gn_ls},  $\lambda=0$.
For the LM and TRF steps,
$\lambda \ge 0$ is determined by the nonlinear optimization method.
We write $\range{A}$ and $\nullspace{A}$ for the range and
null space of a matrix $A$, respectively.

\subsection{Jacobian Structure}
\begin{figure}[htp]
    \centering
    \includegraphics[width=0.6\linewidth]{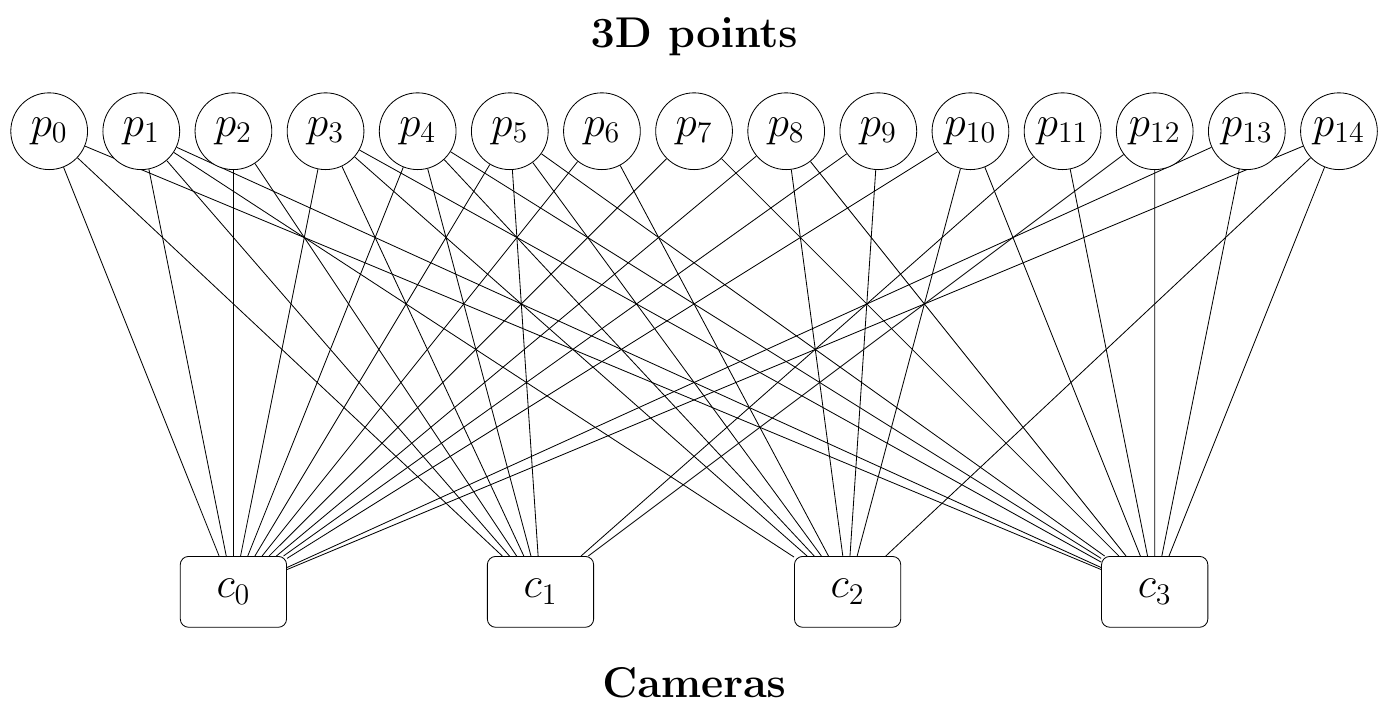}
    \caption{The bipartite visibility graph of $4$ cameras, $15$ points, and $42$ observations.
    A camera vertex is connected to a
point vertex if that point is observed by the camera.}
    \label{fig:visibility_graph}
\end{figure}

\begin{figure}[htb]
    \centering
    \includegraphics[height=0.32\linewidth]{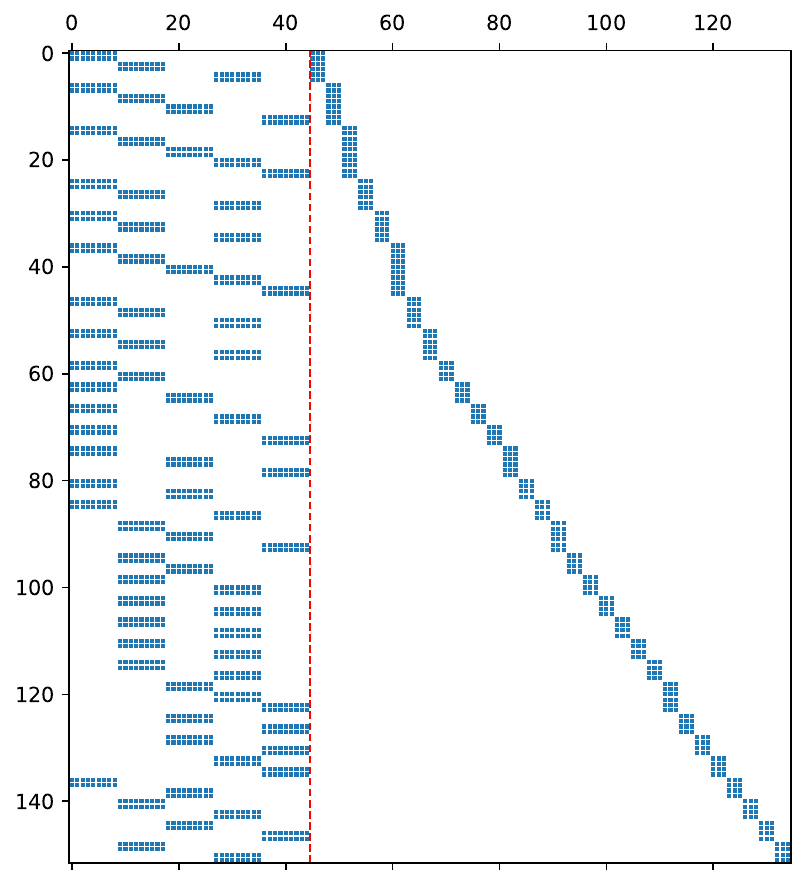}
    \hspace{5em}
    \includegraphics[height=0.32\linewidth]{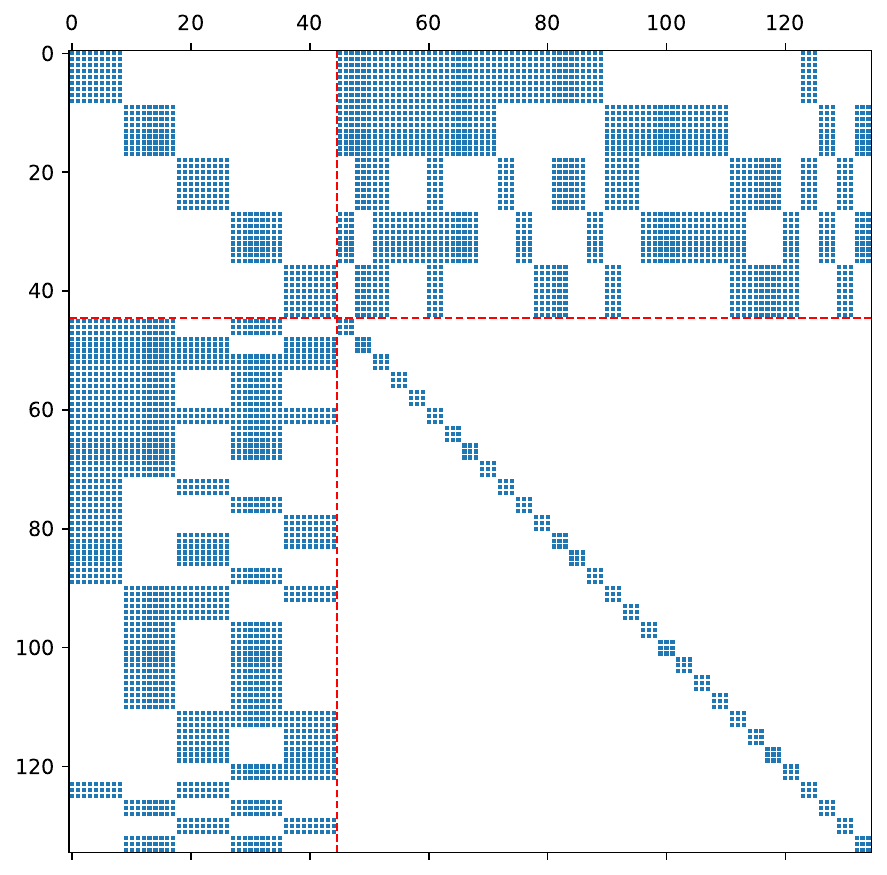}
    \caption{
The sparsity structures of the Jacobian (left) and the GN approximation to the Hessian (right) for a BA problem.
The red dotted lines indicate the block partitions.}
    \label{fig:Jacobian-and-Hessian}
\end{figure}

The Jacobian arising from BA has a characteristic block-sparse structure.
Each residual $r_{ij}$ depends only on the parameters of camera $i$ and point $j$. Consequently, the corresponding block row of the Jacobian contains only two nonzero blocks,
${\partial r_{ij}}/{\partial c_i}$ and
${\partial r_{ij}}/{\partial p_j}$.
The observation set $\Omega=\{(i,j)\}$ can be represented by a bipartite
\emph{visibility graph}, whose vertices consist of cameras and 3D points,
with an edge $(i,j)$ if point $j$ is observed by camera $i$.
The visibility graph directly determines the block sparsity pattern of the
Jacobian: each observation $(i,j)$ contributes the residual block $r_{ij}$ and thus the $A_{ij}$ and
$B_{ij}$ blocks of the Jacobian.
Figure~\ref{fig:visibility_graph} illustrates an example of a visibility graph.
Under the partition of the camera and point parameters,
the columns of $J$ and the solution vector $y$ are partitioned conformably
as
$J=[J_c, J_p]$ and $y\trans = [y_c\trans, y_p\trans]$,
where
$J_{c} \in \RR^{m \times 9n_c}$ and $J_p \in \RR^{m \times 3n_p}$.
The camera column blocks (of block size $9$) of $J_c$ have mutually disjoint row support,
as do the point column blocks (of block size $3$) of $J_p$.
Consequently, column blocks associated with different cameras or different
points are structurally orthogonal.
Correspondingly, the GN Hessian matrix takes the $2 \times 2$ block form
\begin{equation}
H = J\trans J
=
\begin{bmatrix}
J_c\trans J_c & J_c\trans J_p \\
J_p\trans J_c & J_p\trans J_p
\end{bmatrix} \ ,
\label{eq:ba_hessian}
\end{equation}
where the diagonal blocks $J_c\trans J_c$ and $J_p\trans J_p$ are block diagonal (with block sizes $9$ and $3$, respectively).
These block structures are due to the fact that
no individual residual involves two different cameras or two different 3D points.
In other words,
each block row (of size $2$) of $J$ contains exactly one
camera block in $J_c$ and one point block in $J_p$.
The off-diagonal blocks $J_c\trans J_p$ and $J_p\trans J_c$ capture the coupling between cameras and points induced by the visibility graph.
The structures of the Jacobian matrix and GN matrix are shown in Figure~\ref{fig:Jacobian-and-Hessian}.

\subsection{Reduced Least-Squares Problems and Schur Complements}

The block structure of $J_p$ allows the point variables $y_p$ to be
eliminated efficiently using a QR factorization of $J_p$.
Since column blocks associated with different 3D points have disjoint row
support, the QR factorization can be performed independently for each
point column block. In particular, during the modified Gram--Schmidt
(MGS) process, each column needs to be orthogonalized only against preceding
columns within the same point block. Consequently, no fill-in is introduced
outside the row support of each block:
\(Q\) has the same block sparsity structure as \(J_p\), while \(R\) is block diagonal with \(3\times3\) diagonal blocks.
Algorithm~\ref{alg:qr} summarizes this structured MGS procedure.
\begin{algorithm}[h!]
\caption{Structured MGS QR factorization of $J_p = QR$.}
\label{alg:qr}
\begin{algorithmic}[1]
    \State $Q=J_p$
    \For{$\ell=1,\ldots,n_p$} \Comment{For each block column of block size $3$}
        \State $k=3(\ell-1)+1$
        \For{$j=k,\ldots,k+2$}
            \For{$i=k,\ldots,j-1$} \Comment{Orthogonalize within the current block}
                \State $r_{ij}=Q_{:,i}\trans Q_{:,j}$
                \State $Q_{:,j}=Q_{:,j}-r_{ij}Q_{:,i}$
            \EndFor
            \State $r_{jj}=\norm{Q_{:,j}}_2$
            \State $Q_{:,j}=Q_{:,j}/r_{jj}$
        \EndFor
    \EndFor
\end{algorithmic}
\end{algorithm}
\subsubsection{Undamped case}
We first consider \eqref{eq:linear_ls} with \(\lambda=0\).
The QR factorization of $J_p$ can be used to eliminate the point variables $y_p$ from the LS problem, resulting in a reduced problem involving only the camera variables $y_c$. The following theorem establishes this reduction.
\begin{theorem}
\label{thm:reduced_ls}
Suppose that $J_p$ has full column rank, and let
$J_p=QR$
be its thin QR factorization, where $Q\trans Q=I$ and $R$ is nonsingular.
Then the LS problem
\begin{equation}
\label{eq:lseq}
\min_y \norm{Jy+r}_2^2
=
\min_{y_c,y_p}
\norm{J_cy_c+J_py_p+r}_2^2
\end{equation}
is equivalent to the reduced LS problem
\begin{equation}
\label{eq:lseq2}
\min_{y_c}
\norm{
(I-QQ\trans)(J_cy_c+r)
}_2^2.
\end{equation}
For any solution $y_c$ of \eqref{eq:lseq2}, the corresponding $y_p$ is
uniquely determined by
\begin{equation}
\label{eq:recover_yp}
Ry_p
=
-Q\trans(r+J_cy_c).
\end{equation}
\end{theorem}
\begin{proof}
Since $QQ\trans$ and $I-QQ\trans$ are orthogonal projectors onto
$\mathcal{R}(J_p)$ and its orthogonal complement, respectively,
and thus $(I-QQ\trans)J_p=0$,
we have
\begin{align}
\norm{Jy+r}_2^2
&= \norm{QQ\trans(Jy+r)+(I-QQ\trans)(Jy+r)}_{2}^2 \\
&=
\norm{QQ\trans(Jy+r)}_2^2
+
\norm{(I-QQ\trans)(Jy+r)}_2^2
\\
&=
\norm{Q\trans(Jy+r)}_2^2
+
\norm{(I-QQ\trans)(Jy+r)}_2^2 \\
&=
\norm{
Q\trans J_cy_c
+
Ry_p
+
Q\trans r
}_2^2
+
\norm{
(I-QQ\trans)(J_cy_c+J_py_p+r)
}_2^2 \label{eq:ls_orthogonal_decomp-2}
\\
&=
\norm{
Q\trans J_cy_c
+
Ry_p
+
Q\trans r
}_2^2
+
\norm{
(I-QQ\trans)(J_cy_c+r)
}_2^2 \ .
\label{eq:ls_orthogonal_decomp}
\end{align}
For any fixed $y_c$, the nonsingularity of $R$ allows us to choose
$y_p$ such that
$Ry_p
=
-Q\trans(r+J_cy_c)$,
which makes the first term in \eqref{eq:ls_orthogonal_decomp} equal to
zero. Therefore,
\begin{equation}
\min_{y}\norm{Jy+r}_2^2
=
\min_{y_c}
\norm{
(I-QQ\trans)(J_cy_c+r)
}_2^2,
\end{equation}
which proves \eqref{eq:lseq2}. The corresponding $y_p$ is then given by
\eqref{eq:recover_yp}.
\end{proof}
Therefore, the reduced LS problem \eqref{eq:lseq2} can be
interpreted as the projection of the original LS problem onto
the orthogonal complement of $\mathcal{R}(Q)=\mathcal{R}(J_p)$.
Furthermore, the normal equations of the original and reduced
LS problems are related through the Schur complement, as shown
in the following theorem.

\begin{theorem}
\label{thm:reduced_ls_schur}
The normal equations of the reduced LS problem
\eqref{eq:lseq2} are identical to the reduced system obtained by
eliminating $y_p$ from the normal equations of the
LS problem \eqref{eq:lseq}. In particular, the normal equation
matrix for the reduced system is the Schur complement of
$J_p\trans J_p$ in the original GN Hessian matrix~\eqref{eq:ba_hessian}.
\end{theorem}

\begin{proof}
The normal equations of the reduced LS problem
\eqref{eq:lseq2} are
\begin{equation}
\label{eq:normaleq}
J_c\trans(I-QQ\trans)J_c y_c
=
-J_c\trans(I-QQ\trans)r.
\end{equation}
On the other hand, the normal equations of the original LS
problem \eqref{eq:lseq} can be written in block form as
\begin{equation}
\label{eq:H}
\begin{bmatrix}
J_c\trans J_c & J_c\trans J_p \\
J_p\trans J_c & J_p\trans J_p
\end{bmatrix}
\begin{bmatrix}
y_c \\ y_p
\end{bmatrix}
=
-\begin{bmatrix}
J_c\trans r \\
J_p\trans r
\end{bmatrix}.
\end{equation}
Eliminating $y_p$ from \eqref{eq:H}
yields the reduced system
$S y_c = b_c$,
where
$S
=
J_c\trans J_c
-
J_c\trans J_p
(J_p\trans J_p)\inv
J_p\trans J_c$
 and
$b_c = -J_c\trans r
+
J_c\trans J_p
(J_p\trans J_p)\inv
J_p\trans r$.
Using $J_p=QR$ and $Q\trans Q=I$, we obtain
$J_p(J_p\trans J_p)\inv J_p\trans
=
QR(R\trans R)\inv R\trans Q\trans =
QQ\trans$.
The Schur complement therefore satisfies
$S
=
J_c\trans J_c
-
J_c\trans QQ\trans J_c =
J_c\trans(I-QQ\trans)J_c$.
Similarly,
the right-hand side satisfies
$b_c
=
-J_c\trans
\left(
I-J_p(J_p\trans J_p)\inv J_p\trans
\right)r =-
J_c\trans(I-QQ\trans)r$.
Hence, the reduced system is identical to
\eqref{eq:normaleq}.
\end{proof}

\subsubsection{Damped case}
Next, we consider \eqref{eq:linear_ls} with $\lambda>0$. Since $D$ is diagonal,
we partition it conformably as before,
$D=\diag(D_c, D_p)$.
Then, the LS problem \eqref{eq:linear_ls} can be written as
$
\min_{y}
\norm{
\widehat J y+\widehat r
}_2^2$,
where
\begin{equation}
\label{eq:hatmatrices}
\widehat J =
\begin{bmatrix}
\widehat J_c & \widehat J_p
\end{bmatrix},
\qquad
\widehat J_c
=
\begin{bmatrix}
J_c\\
\sqrt{\lambda}D_c^{1/2}\\
0
\end{bmatrix},
\qquad
\widehat J_p
=
\begin{bmatrix}
J_p\\
0\\
\sqrt{\lambda}D_p^{1/2}
\end{bmatrix},
\qquad
\widehat r
=
\begin{bmatrix}
r\\
0\\
0
\end{bmatrix}.
\end{equation}
The damped LS problem therefore has the same form as
the undamped problem.
Let
$
\widehat J_p=\widehat Q\widehat R
$
be the thin QR factorization of $\widehat J_p$, with
$\widehat Q\trans\widehat Q=I$.
Applying Theorem~\ref{thm:reduced_ls}
yields
the reduced damped LS problem
\begin{equation}
\label{eq:damped_reduced_ls}
\min_{y_c}
\norm{
(I-\widehat Q\widehat Q\trans)
(\widehat J_cy_c + \widehat r)
}_2^2,
\end{equation}
and
$\widehat R y_p
=
-\widehat Q\trans
(\widehat r + \widehat J_cy_c)$.
Similarly, we can show that the Schur complement satisfies
\begin{align}
S_\lambda
&=
J_c\trans J_c+\lambda D_c
\nonumber -
J_c\trans J_p
(J_p\trans J_p+\lambda D_p)^{-1}
J_p\trans J_c \\
&=
\widehat J_c\trans \left(I - \widehat J_p (\widehat J_p\trans \widehat J_p)\inv \widehat J_p\trans \right) \widehat J_c
=
\widehat J_c\trans
(I-\widehat Q\widehat Q\trans)
\widehat J_c \ ,
\label{eq:damped_schur}
\end{align}
since
$\widehat J_p\trans\widehat J_p
=
J_p\trans J_p+\lambda D_p$,
$
\widehat J_c\trans\widehat J_c
=
J_c\trans J_c+\lambda D_c$,
and
$
\widehat J_c\trans\widehat J_p
=
J_c\trans J_p$.
Thus, the normal equations of
\eqref{eq:damped_reduced_ls} are precisely the corresponding
Schur-complement system.

\paragraph{Computation of $\widehat Q$ and $\widehat R$}
We briefly discuss the computation of the QR factors $\widehat Q$ and
$\widehat R$. A straightforward approach is to apply the same structured
QR procedure, Algorithm~\ref{alg:qr}, directly to $\widehat J_p$.
Since $D_p$ is diagonal, the additional damping rows do not introduce
coupling between different point blocks. Hence, the column blocks of
$\widehat J_p$ remain mutually orthogonal, and Algorithm~\ref{alg:qr}
applies with only the augmented rows included in the inner products and
vector updates.

An alternative approach is particularly attractive when
multiple damping parameters are used
with the same Jacobian matrix.
In this case, the existing QR factors $J_p=QR$ can
be exploited to compute $\widehat Q$ and $\widehat R$ for different values
of $\lambda$. Since
\begin{equation}
\label{eq:Rhat_update}
\widehat R\trans\widehat R =
\widehat J_p\trans\widehat J_p
=
J_p\trans J_p+\lambda D_p
=
R\trans R+\lambda D_p,
\end{equation}
$\widehat R$ can therefore be obtained by a Cholesky factorization of the
right-hand side of \eqref{eq:Rhat_update}. Alternatively, a more
numerically stable approach that avoids forming $R\trans R$
is to apply Givens rotations directly to $R$ together with
the diagonal factor $\sqrt{\lambda}D_p^{1/2}$.
%
Since $R$ is block diagonal with $3\times3$ blocks and $D_p$ is
diagonal, the update can be carried out independently for each 3D point.
For point $j$, let $R_j$ be the corresponding $3\times3$ diagonal block
of $R$, and $D_{p,j}$ the $3\times3$ diagonal submatrix of $D_p$.
A sequence of Givens rotations is applied to the $6\times3$ matrix
such that
\begin{equation}
G_j\trans
\begin{bmatrix}
R_j\\
\sqrt{\lambda}D_{p,j}^{1/2}
\end{bmatrix}
=
\begin{bmatrix}
\widehat R_j\\
0
\end{bmatrix},
\end{equation}
where $G_j$ is orthogonal.
At most six Givens rotations are required.
Further details of this update are given in
Appendix~\ref{app:givens_update}.
Once $\widehat R$ is obtained, $\widehat Q$ can be computed directly as
$\widehat Q
=
\widehat J_p\widehat R^{-1}$.
Alternatively, using $J_p=QR$ gives
\begin{align}
\widehat Q
&=
\begin{bmatrix}
J_p\\
0\\
\sqrt{\lambda}D_p^{1/2}
\end{bmatrix}
\widehat R^{-1}
=
\begin{bmatrix}
QR\widehat R^{-1}\\
0\\
\sqrt{\lambda}D_p^{1/2}\widehat R^{-1}
\end{bmatrix}.
\label{eq:Qhat_update}
\end{align}
In this form, both $R\widehat R^{-1}$ and
$D_p^{1/2}\widehat R^{-1}$ are block diagonal with upper-triangular
$3\times3$ blocks. These blocks can be computed independently for each
3D point, followed by the corresponding blockwise multiplication with $Q$.
%

We conclude this subsection by discussing the advantages and disadvantages of
solving the reduced LS problem compared to the full problem.
One disadvantage is that the reduced
LS matrix, $(I-QQ\trans)J_c$, and the normal matrix $S$ are
generally denser than their counterparts in the full problem. Explicitly
forming and factorizing these matrices can therefore be 
expensive. Although iterative methods
do not require the reduced matrices to be formed explicitly, the lack of
explicit access to their entries can make the construction of effective
preconditioners more challenging.

On the other hand, the reduced formulation offers several potential
advantages. First, eliminating the point variables reduces the dimension of
the problem, and the reduced system also has a smaller condition number
\cite[\S 5.3]{linear_template}. Second, eliminating one class of variables removes
the direct coupling between camera and point variables. Such a reduction can
be beneficial when different types of variables exhibit different convergence
behavior in an iterative method. Finally, for the BA problems considered in
this work, we observe strong block diagonal dominance in the reduced systems.
This structure is not present in the full system and can be exploited to
construct effective preconditioners.
In the following sections, we focus on solving the reduced LS
problem~\eqref{eq:lseq2} using preconditioned Krylov subspace methods.

\subsection{Preconditioned Conjugate Gradient Method for Least Squares}
Krylov subspace methods are widely used for solving large and sparse linear
systems.
The conjugate gradient (CG) method is one of the most
commonly used methods for symmetric positive definite (SPD) systems. For an LS
problem,
$\min_x \norm{Ax-b}_2^2$,
CG can be applied to the normal equations
$A\trans A x=A\trans b$.
Explicitly forming the normal matrix, however, is generally undesirable,
particularly for ill-conditioned problems, since the condition number
$\kappa(A\trans A)=\kappa(A)^2$.
The CGNR method~\cite{saad-linear} (also known as CGLS~\cite{LSQR}) is an algebraic
rearrangement of CG applied to the normal equations that avoids explicitly
forming the normal matrix. It requires only matrix-vector
multiplications (matvecs) with $A$ and $A\trans$. Thus, CGNR retains the
mathematical properties of CG applied to the normal equations while carrying
out the computation directly with the LS matrix.

Effective preconditioning accelerates convergence for ill-conditioned
LS problems.
Right preconditioning with $x=R^{-1}y$ gives
$\min_y\norm{AR^{-1}y-b}_2^2$, with normal equations
$R\invt A\trans A R^{-1}y=R\invt A\trans b$.
Thus, applying CGNR to a right-preconditioned LS problem is equivalent
to applying CG to the normal equations with \emph{split preconditioning}.
%
Alternatively,
given an SPD preconditioner $M\approx A\trans A$,
CGNR can be formulated to apply $M^{-1}$ directly without
requiring a factorization of $M$.
Since
$M^{-1}A\trans A$
is self-adjoint in the $M$-inner product,
this
leads to a left-preconditioned CGNR formulation.
In this work, we use this formulation of
preconditioned CGNR (PCGNR) given in
Algorithm~\ref{alg:cgnr}; see, e.g., \cite{saad-linear} for its
derivation from preconditioned CG.

\begin{algorithm}[h!]
\caption{Left-preconditioned CGNR}
\label{alg:cgnr}
\begin{algorithmic}[1]
    \State Compute $r_0=b-Ax_0$, $z_0=A\trans r_0$
    \State $u_0=M^{-1}z_0$, $p_0=u_0$
    \For{$j=0,1,\ldots$ until convergence}
        \State $w_j=Ap_j$
        \State $\alpha_j=(z_j,u_j)/\norm{w_j}_2^2$
        \State $x_{j+1}=x_j+\alpha_jp_j$
        \State $r_{j+1}=r_j-\alpha_jw_j$
        \State $z_{j+1}=A\trans r_{j+1}$
        \label{alg:cgnrATline}
        \State $u_{j+1}=M^{-1}z_{j+1}$
        \State $\beta_j=(z_{j+1},u_{j+1})/(z_j,u_j)$
        \State $p_{j+1}=u_{j+1}+\beta_jp_j$
    \EndFor
\end{algorithmic}
\end{algorithm}

We now specialize Algorithm~\ref{alg:cgnr} to the reduced LS problem
\eqref{eq:lseq2}, where
\begin{equation}
\label{eq:reduced_A}
A=PJ_c,
\qquad
b=-Pr,
\qquad
P=I-QQ\trans.
\end{equation}
The matvecs with $A$ and $A\trans$ can be performed without explicitly
forming $PJ_c$ via
$Ax=P(J_cx)$ and $A\trans v=J_c\trans(Pv)$.
As shown in the following proposition, when $A\trans$ is applied to the
LS residual, the application of
$P$ can be omitted.


\begin{proposition}
\label{prop:reduced_cgnr}
Let $r_j$ be the LS residual generated by Algorithm~\ref{alg:cgnr}
applied to the reduced problem \eqref{eq:lseq2}. Then
$r_j\in\mathcal{R}(P)$,
so $Pr_j=r_j$,
for every iteration $j$. Consequently, the normal-equation residual
satisfies
\begin{equation}
\label{eq:reduced_normal_residual}
z_j=A\trans r_j=J_c\trans r_j.
\end{equation}
\end{proposition}

\begin{proof}
Since $b=-Pr$, the initial residual
$r_0=b-Ax_0=-P(r+J_cx_0)$ belongs to $\mathcal{R}(P)$.
Moreover, at each iteration,
$w_j=Ap_j=PJ_cp_j\in\mathcal{R}(P)$.
Therefore, if $r_j\in\mathcal{R}(P)$, the residual update
$r_{j+1}=r_j-\alpha_jw_j$ implies that
$r_{j+1}\in\mathcal{R}(P)$. By induction,
$r_j\in\mathcal{R}(P)$ for every $j$.
Since $P$ is an orthogonal projector, $Pr_j=r_j$.
Using $P\trans=P$,
\eqref{eq:reduced_normal_residual} follows.
\end{proof}
By Proposition~\ref{prop:reduced_cgnr},
the transpose matvec in Algorithm~\ref{alg:cgnr} simplifies to
\begin{align}
z_{j}
&=
A\trans r_{j}
=
J_c\trans P r_{j} =J_c\trans r_{j}.
\label{eq:ln7-alt}
\end{align}

\section{Preconditioners for Reduced Least-Squares Systems}
\label{sec:prec}
The preceding discussion shows that CGNR can be applied efficiently to the
reduced LS problem without explicitly forming either the reduced LS matrix
$A=(I-QQ\trans)J_c$ or its normal-equation matrix $S=A\trans A$.
Therefore, preconditioning the reduced CGNR iterations amounts to constructing
an effective approximation to the Schur complement $S$ that can be applied
efficiently without explicitly forming $S$. In this section, we develop
preconditioners that exploit the block structure of the BA problem.

\subsection{Block-Diagonal Preconditioner}
A natural preconditioner for the reduced normal matrix
$S_\lambda$ in \eqref{eq:damped_schur}
is its block-diagonal part
$    B_\lambda
    =
    \operatorname{blkdiag}(S_\lambda)$,
where each $9\times 9$ block corresponds to the parameters of one
camera. Writing
$S_\lambda = B_\lambda + E_\lambda$,
the matrix $E_\lambda$ contains the off-block-diagonal camera
couplings omitted by the preconditioner. Since $B_\lambda$ and
$E_\lambda$ have disjoint supports,
$
    \norm{S_\lambda}_F^2
    =
    \norm{B_\lambda}_F^2
    +
    \norm{E_\lambda}_F^2$.
Empirically, the block-diagonal part contains a substantial fraction
of the Frobenius norm of $S_\lambda$. The following proposition gives
a necessary and sufficient condition under which the associated
block-Jacobi iteration is convergent in the
$S_\lambda$-norm.

\begin{proposition}
\label{prop:block_jacobi_convergence}
Suppose that $S_\lambda$ is SPD and let $B_\lambda$ be its
block-diagonal part. Then $B_\lambda$ is SPD and hence nonsingular,
so the block-Jacobi iteration for $S_\lambda y=g$,
\begin{equation}
   y^{(k+1)}
    = y^{(k)}
    + B_\lambda^{-1}\left(g-S_\lambda y^{(k)}\right),
\end{equation}
is well defined. Its error-propagation matrix
$G_\lambda=I-B_\lambda^{-1}S_\lambda$ satisfies
$
    \norm{G_\lambda}_{S_\lambda}
    = \rho(G_\lambda),
$
where $\norm{\cdot}_{S_\lambda}$ denotes the induced $S_\lambda$-norm,
and $\rho(\cdot)$ denotes the spectral radius.
Consequently, the iteration is a contraction in the $S_\lambda$-norm
precisely when $\rho(G_\lambda)<1$, which is equivalent to
$
    2B_\lambda-S_\lambda\succ0.
$
\end{proposition}
%
%

Table~\ref{tab:bdiag-metrics} reports the relative Frobenius norms of
the block-diagonal and off-block-diagonal parts, together with the
contraction factor
$\rho(I-B_\lambda^{-1}S_\lambda)$, for the BA problems considered in
this work. For each problem, the Jacobian is evaluated at the initial
parameter vector supplied with the BA problem.
For each problem, the Jacobian and damping parameter are
taken from the first linear system generated by the nonlinear solver.
The damping matrix is $D=I$, and the value of $\sqrt{\lambda}$ is
reported in the table. The Frobenius-norm ratios measure the
concentration of the matrix entries in the diagonal blocks, whereas
the spectral radius directly determines the convergence factor of
the associated block-Jacobi iteration.

\begin{table}[h!]
\centering
\begin{tabular}{lcccc}
\hline
Problem
&
$\sqrt{\lambda}$
&
$\dfrac{\norm{B_\lambda}_F}{\norm{S_\lambda}_F}$
&
$\dfrac{\norm{E_\lambda}_F}{\norm{S_\lambda}_F}$
&
$\rho(I-B_\lambda^{-1}S_\lambda)$
\tabularnewline
\hline
Ladybug   & $4.1\times 10^{-2}$ & 0.928 & 0.373 & 0.99436 \tabularnewline
Trafalgar & $1.7\times 10^{-2}$ & 0.952 & 0.306 & 0.99913 \tabularnewline
Dubrovnik & $5.4\times 10^{-3}$ & 0.961 & 0.277 & 0.99994 \tabularnewline
Venice    & $1.8\times 10^{-2}$ & 0.985 & 0.175 & 0.99934 \tabularnewline
Final     & $1.1\times 10^{-3}$ & 0.981 & 0.195 & 0.99999 \tabularnewline
\hline
\end{tabular}
\captionsetup{belowskip=0pt}
\caption{Damping parameter, relative Frobenius norms of the block-diagonal and
off-block-diagonal parts of the reduced normal matrix, together with
the contraction factor of the associated block-Jacobi iteration.}
\label{tab:bdiag-metrics}
\end{table}

Each diagonal block of $B_\lambda$ admits an independent Cholesky
factorization, and application of the preconditioner requires only
independent triangular solves. Both the block factorizations and the
subsequent preconditioner applications can therefore be carried out
in parallel across cameras.
Furthermore, the special sparsity structure of the BA Jacobian and
the structured QR factorization permit the diagonal blocks of
$S_\lambda$ to be constructed efficiently without forming either the
full reduced matrix $S_\lambda$ or the intermediate matrix
$\widehat Q\trans\widehat J_c$. The implementation is described in
Section~\ref{sec:implementation_block_diagonal}.

Although the block-diagonal part accounts for most of the Frobenius
norm of $S_\lambda$, the contraction factors are close to one for all
five problems. Thus, concentration of the matrix entries in the
diagonal blocks does not by itself imply rapid convergence of the
block-Jacobi iteration. As shown in the next subsection, the slow
contraction is associated with eigenvalues of the preconditioned
matrix $B_\lambda^{-1}S_\lambda$ that lie close to zero. This
observation motivates the use of deflation.

\subsection{Gauge Modes and Near-Null Space}
\label{sec:gauge}
In the absence of external reference constraints,
the predicted image coordinates
are invariant under a global similarity transformation of the scene and
camera configuration. For a connected, nondegenerate Euclidean BA problem,
this invariance gives rise to
gauge freedoms, corresponding to global translation, rotation,
and uniform scaling~\cite{triggs2000bundle,kanatani2001gauges},
which yield seven independent gauge vectors
that belong to $\nullspace{J}$. Thus, the GN matrix $H=J\trans J$ is singular.
The undamped normal equations remain consistent, although their solution
is not unique.
Adding any linear combination of the gauge vectors to a solution leaves
both the LS residual and the normal-equation residual unchanged, so the
residuals provide convergence measures
that do not depend on the chosen gauge representative.

Gauge freedom can be removed by explicitly
fixing suitable camera or point parameters.
Alternatively, we retain the free-gauge
formulation ~\cite{kanatani2001gauges,bartoli2003gauge,zhang2018gauge}
of the  Bundle Adjustment in the Large (BAL) problems~\cite{balwebsite,1888028.1888032}.
In this formulation, the singular linearized problem can be handled using
a pseudoinverse or through damping introduced by the LM method.
In the damped GN matrix, exact gauge vectors obtain their energy entirely
from regularization. Weak regularization can therefore leave these directions
as low-energy modes.
Numerical Jacobian computation can also perturb the exact null space.
Block-Jacobi preconditioning can leave small eigenvalues associated
with the gauge directions.
These observations motivate using the geometric gauge space as an
approximate low-energy coarse space for deflation.

We next relate the gauge modes of the full
GN matrix to those of the reduced normal matrix.
Using the camera--point partition in \eqref{eq:ba_hessian}, write
\begin{equation}
    H=
    \begin{pmatrix}
        H_{cc} & H_{cp} \\
        H_{pc} & H_{pp}
    \end{pmatrix}
    =
    \begin{pmatrix}
         J_c\trans J_c
        &
         J_c\trans J_p
        \\
         J_p\trans J_c
        &
         J_p\trans J_p
    \end{pmatrix}.
\end{equation}
Assuming that $H_{pp}$ is SPD,
the corresponding
reduced normal matrix is the Schur complement
$
S
    =
    H_{cc}
    -
    H_{cp}H_{pp}^{-1}H_{pc}$.
Let $(\theta,v)$ be an eigenpair of $H$, with
$H v=\theta v$ and
$v\trans = (v_c\trans, v_p\trans)$.
Provided that $H_{pp}-\theta I$ is nonsingular, elimination of $v_p$
gives
 \begin{equation}
    \left[
        H_{cc}
        -
        H_{cp}
        (H_{pp}-\theta I)^{-1}
        H_{pc}
    \right]v_c
    =
    \theta v_c,
 \end{equation}
which is a nonlinear eigenvalue problem in $\theta$.
The eigenvalues of $H$ do not, in general, coincide with
those of $S$.
%
For an exact null vector, however, the relationship is direct: setting
$\theta=0$ gives
$S v_c=0$.
Thus, the camera component of each null vector of $H$ is a
null vector of $S$. Conversely, each
$v_c\in\nullspace{S}$ can be extended to a null
vector of $H$ via
$v_p=-H_{pp}^{-1}H_{pc}v_c$.
%
For a near-null vector, the appropriate relationship is expressed in
terms of energy rather than an exact eigenvector correspondence.
The Schur complement satisfies the variational identity~\cite{boyd2004convex}
\begin{equation}
    v_c\trans S v_c
    =
    \min_w
    \begin{pmatrix}
        v_c\\w
    \end{pmatrix}\trans
    H
    \begin{pmatrix}
        v_c\\w
    \end{pmatrix}.
\end{equation}
For any $v\trans=(v_c\trans,v_p\trans)$ with $v_c\ne0$,
choosing $w=v_p$ gives
\begin{align}
    v_c\trans S v_c
    \leq
    v\trans
    H
    v
    .
\end{align}
The Rayleigh quotient of $v_c$ with respect to $S$ then
satisfies
\begin{equation}
    R(S, v_c) =
    \frac{(S v_c, v_c)}{(v_c, v_c)}
    \leq
    \alpha_c^{-2} R(H,v), \qquad
    \alpha_c = \frac{\norm{v_c}}{\norm{v}}.
\end{equation}
For an eigenvector of $H$ with eigenvalue $\theta$, $R(H,v)=\theta$.
Consequently, provided that $\theta$ is small
and $\alpha_c$ is not too small,
$v_c$ is a low-energy vector of the reduced system.
Thus, the camera components of approximate gauge vectors provide reduced
low-energy directions when their full-system Rayleigh quotients are
sufficiently small relative to $\alpha_c^2$.
The same variational argument applies to the damped matrix
$H_\lambda=H+\lambda D$ and its Schur complement $S_\lambda$.
%

\begin{figure}[htbp]
    \centering
    \captionsetup{skip=3pt}
    \captionsetup[subfigure]{skip=2pt}
    \begin{subfigure}[b]{0.48\textwidth}
        \centering
        \includegraphics[width=\linewidth]{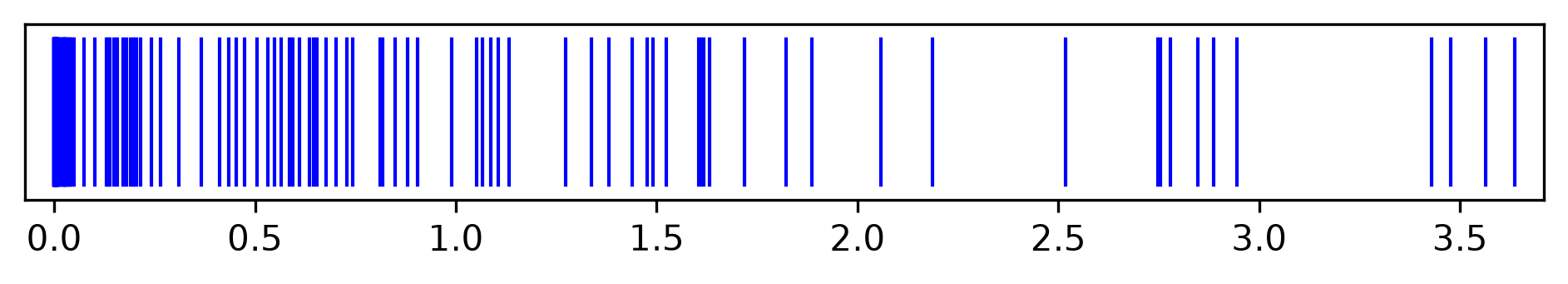}
        \caption{Reduced matrix $S$.}
        \label{fig:eigenvalues-S}
    \end{subfigure}\hfill
    \begin{subfigure}[b]{0.48\textwidth}
        \centering
        \includegraphics[width=\linewidth]{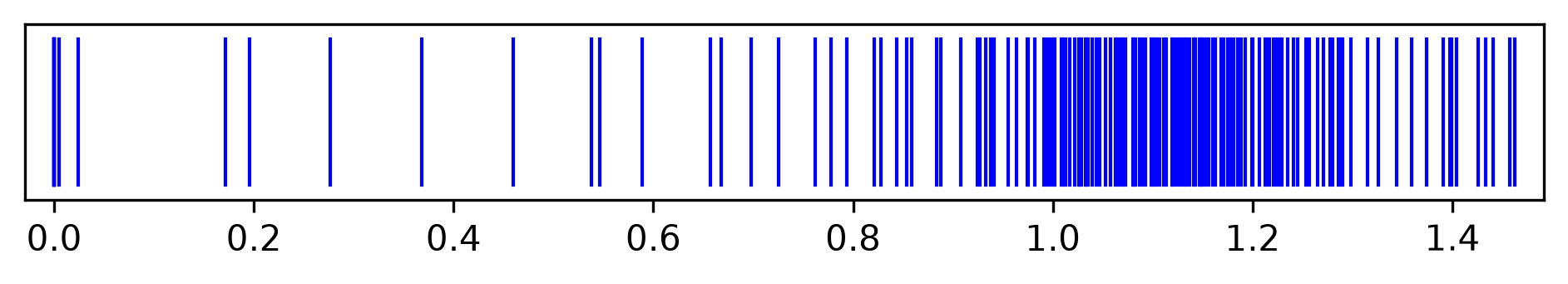}
        \caption{Preconditioned matrix $B^{-1}S$.}
        \label{fig:eigenvalues-BinvS}
    \end{subfigure}

    \setlength{\belowcaptionskip}{0pt}
    \caption{Reduced spectra before and after block-Jacobi preconditioning.}
    \label{fig:reduced-spectra}
\end{figure}

To illustrate this spectral structure, we examine the eigenvalues of
the reduced normal matrix $S$ and
block-preconditioned matrix $B^{-1}S$. As shown in
Figure~\ref{fig:reduced-spectra}, both spectra contain several modes
near zero. Block-diagonal preconditioning clusters the remaining
eigenvalues more tightly around one, indicating that it is effective
for much of the spectrum, but it does not eliminate the near-zero
modes associated with the gauge freedoms. For the finite-difference
Jacobians considered here, these modes generally appear as small
positive eigenvalues rather than exact zeros; damping also lifts the
gauge modes while leaving them near the lower end of the spectrum.
These small eigenvalues can dominate the effective condition number
and limit the improvement in Krylov convergence obtained from
block-diagonal preconditioning alone. A robust preconditioner should
therefore treat the gauge subspace explicitly. This observation
motivates the deflation strategy developed in subsection~\ref{sec:defl}, which separates the
gauge modes from their complement.

\subsubsection{Construct the Gauge Vectors}
\label{sec:construct-gauge}
The null-space vectors associated with the BA gauge freedoms can be obtained by considering infinitesimal global similarity transformations of the camera and point parameters. Each such transformation defines a differentiable curve in the BA parameter space along which the predicted image coordinates, and hence the residual function, remain unchanged. The tangent vector to this level curve at the identity transformation therefore lies in the null space of the Jacobian.

For scalar-valued functions, this observation corresponds to the
familiar fact that tangent vectors to a level set are orthogonal to
its gradient; see \cite[Section~4.5.2]{daners2023vector}. Its
vector-valued counterpart follows directly from the Jacobian chain
rule for compositions of vector-valued functions; see
\cite[Corollary~4.19]{daners2023vector}, which leads to the following proposition.

%
\begin{proposition}
\label{thm:invariance_nullspace}
Let $F:\RR^n\to\RR^m$ be differentiable at $x_0\in\RR^n$,
and let $\phi:(-\delta,\delta)\times\RR^n\to\RR^n$ satisfy
$\phi(0,x_0)=x_0$ and
$F(\phi(\varepsilon,x_0))=F(x_0)$ for all
$\varepsilon\in(-\delta,\delta)$.
If $\varepsilon\mapsto\phi(\varepsilon,x_0)$ is differentiable
at $\varepsilon=0$, then
\[
J_F(x_0)v(x_0)=0,
\qquad
v(x_0)=
\left.\partial_\varepsilon\phi(\varepsilon,x_0)\right|_{\varepsilon=0},
\]
where $J_F(x_0)$ is the Jacobian of $F$ at $x_0$.
If $v(x_0)\neq 0$, $J_F(x_0)$ has a nontrivial kernel.
\end{proposition}
\begin{proof}
Differentiate $F(\phi(\varepsilon,x_0)) = F(x_0)$ with respect to
$\varepsilon$ at $\varepsilon=0$. Since the right-hand side is constant,
the chain rule gives
\begin{equation}
J_F(\phi(0,x_0))
\left.
{\partial_{\varepsilon} \phi(\varepsilon,x_0)}
\right|_{\varepsilon=0}
=0.
\end{equation}
The result follows from $\phi(0,x_0)=x_0$ and the definition of $v(x_0)$.
\end{proof}
We now apply Proposition~\ref{thm:invariance_nullspace} to the gauge transformations.
In this setting, $F$ represents the BA residual function and $x$ represents all
the camera and point parameters.
Recall that in the pinhole camera model, we have the camera-frame coordinates given by
$u_{ij} = R_i p_j + t_i$.
A global similarity transformation can be written as
\begin{align}
    p_j' &= sGp_j + a \\
    R_i' &= R_iG\trans \\
    t_i' &= st_i - R_iG\trans a,
\end{align}
where $s\in \RR$ is the global scale, $G \in SO(3)$ defines the global rotation and
$a \in \RR^3$ is the global translation,
such that
\begin{align}
    u_{ij}' &= R_i' p_j' + t_i' = R_iG\trans (sGp_j + a) + st_i - R_iG\trans a \\
    &= s(R_ip_j + t_i) = su_{ij}.
\end{align}
Since the projection is divided by its third coordinate, see \eqref{eq:vij}, the scalar
$s$ cancels, so that all the predicted image coordinates $q_{ij}$ and thus the residuals $r_{ij}$ remain unchanged.


\subsubsection{Global translation}

A global translation can be written as
\begin{align}
    p_j' = p_j + a \ , \qquad t_i'=t_i - R_i a \ ,
\end{align}
for all $j$ and $i$, where $a\in\mathbb{R}^3$ is the global
translation vector.
That is, all 3D points and camera centers are translated by the same
vector $a$.
Since $t_i$ represents the translation component of the world-to-camera
transformation rather than the camera position, the corresponding change
in $t_i$ is $-R_i a$.
This yields three gauge directions, since $a$ has three independent
components.
More precisely, let
\begin{equation}
e_1\trans =
\begin{bmatrix}
1, & 0, & 0
\end{bmatrix},
\qquad
e_2\trans =
\begin{bmatrix}
0, & 1, & 0
\end{bmatrix},
\qquad
e_3\trans =
\begin{bmatrix}
0, & 0, & 1
\end{bmatrix}.
\end{equation}
Define the transformation
$\phi^{(k)}(\varepsilon,x)$, whose blocks
corresponding to $p_j$ and $t_i$ are
\begin{align}
\label{eq:phi_pj}
\phi_{p_j}^{(k)}(\varepsilon,x)
&= p_j + \varepsilon e_k \ , \\
\label{eq:phi_ti}
\phi_{t_i}^{(k)}(\varepsilon,x)
&= t_i - \varepsilon R_i e_k \ ,
\end{align}
for all $j$ and $i$ and $k=1,2,3$.
All other parameter blocks remain unchanged from their values in $x$.
Differentiating \eqref{eq:phi_pj} and \eqref{eq:phi_ti} with respect to
$\varepsilon$ at $\varepsilon=0$ yields the
$k$th translation gauge vector $v^{(k)}$,
whose $p_j$- and $t_i$-blocks are
\begin{equation}
v_{p_j}^{(k)} = e_k \ ,
\qquad
v_{t_i}^{(k)} = -R_i e_k \ ,
\end{equation}
with all other blocks equal to zero.


\subsubsection{Global scale}
A global scale transformation scales all points and all camera translations
by the same factor $s>0$, i.e.,
\begin{align}
    p_j' = s p_j \ , \qquad t_i' = s t_i \ ,
\end{align}
for all $j$ and $i$.
This yields one gauge direction.
Define the corresponding blocks of the transformation
$\phi(\varepsilon,x)$ as
\begin{align}
\label{eq:phi_scale_pj}
    \phi_{p_j}(\varepsilon,x)
    &= \exp(\varepsilon) p_j \ , \\
\label{eq:phi_scale_ti}
    \phi_{t_i}(\varepsilon,x)
    &= \exp(\varepsilon) t_i \ ,
\end{align}
for all $j$ and $i$.
All other parameter blocks are identical to
the corresponding blocks of $x$.
Differentiating \eqref{eq:phi_scale_pj} and \eqref{eq:phi_scale_ti}
with respect to $\varepsilon$ at $\varepsilon=0$ yields the
scale gauge vector $w$, whose $p_j$- and $t_i$-blocks are
\begin{equation}
    w_{p_j} = p_j \ ,
    \qquad
    w_{t_i} = t_i \ ,
\end{equation}
with all other blocks equal to zero.

\subsubsection{Global rotation}

Lastly, we derive the camera rotation gauge directions.
A global rotation can be written as
\begin{equation}
    p_j' = G p_j \ , \qquad R_i'=R_i G\trans,
\end{equation}
for all $j$ and $i$, where $G\in\mathrm{SO}(3)$ is a rotation
matrix.
This transformation globally rotates the 3D reconstruction while preserving
the camera-frame coordinates $R_i p_j+t_i$.
In our BA formulation, rotations are represented using
axis--angle vectors instead of rotation matrices, so that
\begin{equation}
    R_i=\exp(\crmat{\omega_i}), \qquad
    G=\exp(\crmat{\rho}).
\end{equation}
Global rotations give rise to three gauge directions,
corresponding to infinitesimal rotations around the $x$-, $y$-, and
$z$-axes.

\begin{theorem}
\label{thm:rotation_gauge}
Let $e_k$, $k=1,2,3$, denote the canonical basis vectors of
$\mathbb{R}^3$. The $k$th global rotation gauge vector $z^{(k)}$
has point and camera-rotation blocks
\begin{equation}
\label{eq:rotation_gauge_blocks}
    z_{p_j}^{(k)}
    =
    \crmat{e_k}p_j
    =
    e_k\times p_j,
    \qquad
    z_{\omega_i}^{(k)}
    =
    -J_r(\omega_i)\inv e_k,
\end{equation}
for all $j$ and $i$, respectively, where $J_r(\omega_i)$ is the
right Jacobian of $\mathrm{SO}(3)$. All other blocks of
$z^{(k)}$ are zero.
\end{theorem}

\begin{proof}
For $k=1,2,3$, consider the rotation
    $G^{(k)}(\varepsilon)
    =
    \exp\left(\varepsilon\crmat{e_k}\right)$.
The $p_j$-block of the corresponding transformation
$\phi^{(k)}(\varepsilon,x)$ is
\begin{align}
\label{eq:phi_rot_pj}
    \phi_{p_j}^{(k)}(\varepsilon,x)
    &=
    G^{(k)}(\varepsilon)p_j .
\end{align}
Differentiating \eqref{eq:phi_rot_pj} with respect to
$\varepsilon$ gives
\begin{align}
    \partial_\varepsilon
    \phi_{p_j}^{(k)}(\varepsilon,x)
    &=
    \partial_{\varepsilon}
\exp\left(\varepsilon \crmat{e_k}\right) p_j
=
    \crmat{e_k}
    \exp\left(\varepsilon\crmat{e_k}\right)p_j.
\end{align}
Therefore, at $\varepsilon=0$, we obtain the $p_j$-block of the gauge vector as
\begin{equation}
    z_{p_j}^{(k)}
    =
    \left.
    \partial_\varepsilon
    \phi_{p_j}^{(k)}(\varepsilon,x)
    \right|_{\varepsilon=0}
    =
    \crmat{e_k}p_j
    =
    e_k\times p_j.
\end{equation}
For the camera rotation, $\phi^{(k)}_{\omega_i}$, the $\omega_i$-block of
$\phi^{(k)}$, must satisfy
\begin{align}
\label{eq:phi_rot_omega_i}
    \exp\left(
        \crmat{\phi_{\omega_i}^{(k)}}
    \right)
    &=
    \exp\left(\crmat{\omega_i}\right)
    \exp\left(-\varepsilon\crmat{e_k}\right).
\end{align}
Applying Lemma~\ref{lem:so3_exp_derivative}
and differentiating both sides of
\eqref{eq:phi_rot_omega_i} with respect to $\varepsilon$ gives
\begin{align}
    \exp\left(
        \crmat{\phi_{\omega_i}^{(k)}}
    \right)
    \crmat{
        J_r\left(
            \phi_{\omega_i}^{(k)}
        \right)
        \partial_\varepsilon
        \phi_{\omega_i}^{(k)}
    }
    =
    -\exp\left(\crmat{\omega_i}\right)
    \crmat{e_k}
    \exp\left(-\varepsilon\crmat{e_k}\right).
\end{align}
At $\varepsilon=0$, since
$\phi_{\omega_i}^{(k)}(0,x)=\omega_i$ and
$    z_{\omega_i}^{(k)}
    =
    \left.
    \partial_\varepsilon
    \phi_{\omega_i}^{(k)}
    \right|_{\varepsilon=0}$,
we obtain
\begin{equation}
    \exp\left(\crmat{\omega_i}\right)
    \crmat{
        J_r(\omega_i)z_{\omega_i}^{(k)}
    }
    =
    -\exp\left(\crmat{\omega_i}\right)\crmat{e_k}.
\end{equation}
Canceling $\exp(\crmat{\omega_i})$ from both sides and using
the injectivity of the cross-product map, we obtain
    $J_r(\omega_i)z_{\omega_i}^{(k)}
    =
    -e_k$,
and hence
    $z_{\omega_i}^{(k)}
    =
    -J_r(\omega_i)\inv e_k$.
This proves \eqref{eq:rotation_gauge_blocks}.
\end{proof}
Let $\theta=\norm{\phi}$.
The right Jacobian of $\mathrm{SO}(3)$, $J_r(\phi)$, and its inverse
are given by \cite[p.~40]{chirikjian2011stochastic2}
\begin{align}
    J_r(\phi)
    &=
    I
    -
    \frac{1-\cos\theta}{\theta^2}\crmat{\phi}
    +
    \frac{\theta-\sin\theta}{\theta^3}\crmat{\phi}^2 \\
    J_r(\phi)\inv
    &=
    I
    +
    \frac{1}{2}\crmat{\phi}
    +
    \frac{2-\theta\cot(\theta/2)}{2\theta^2}
    \crmat{\phi}^2.
\end{align}
At $\phi=0$, both expressions are defined by continuity, with
$J_r(0)=J_r(0)\inv=I$.
Consequently, with $\theta_i=\norm{\omega_i}$, the camera-rotation
block can be written explicitly as
\begin{equation}
    z_{\omega_i}^{(k)}
    =
    \begin{cases}
    -\left[
        I
        +\dfrac{1}{2}\crmat{\omega_i}
        +
        \dfrac{2-\theta_i\cot(\theta_i/2)}{2\theta_i^2}
        \crmat{\omega_i}^2
    \right]e_k,
    & \omega_i \neq 0, \\[2ex]
    -e_k,
    & \omega_i = 0.
    \end{cases}
\end{equation}

\subsection{Explicit and Implicit Gauge-Mode Deflation}
\label{sec:defl}

A standard strategy for treating isolated near-zero eigenvalues is
deflation. In the present setting, the deflation space is constructed
from the camera components of the gauge and near-gauge modes identified
in the previous subsection.
The objective is to modify the spectral effect of these modes
while preserving the action of the preconditioner on
their complement.

We consider two approaches. Explicit deflation incorporates a
low-rank correction into the preconditioner, whereas implicit
deflation projects the selected modes out of the Krylov iteration.
When the deflation space is an exact invariant subspace, the explicit
and implicit approaches map the selected eigenvalues to one and zero,
respectively, while leaving the remaining eigenvalues unchanged.
When the gauge vectors only approximate the relevant low-eigenvalue
subspace, the precise spectral effects depend on the quality of the
deflation space, but both approaches continue to target the modes
responsible for slow convergence.

\subsubsection{Explicit Deflation}
The first approach incorporates deflation explicitly into the
preconditioner through a low-rank correction. For an exact invariant
subspace, this correction maps the targeted eigenvalues to one while
leaving the remaining eigenvalues unchanged.
\begin{proposition}
\label{prop:explicit_deflation}
Suppose the SPD matrix $S\in\RR^{n\times n}$ has
eigendecomposition $S=\sum_{i=1}^{n}\lambda_i u_i u_i\trans$,
where the eigenvectors $u_i$ are orthonormal.
For $1\leq k\leq n$, define $U_k=[u_1\ \cdots\ u_k]$,
$D_k=\operatorname{diag}(\lambda_1,\ldots,\lambda_k)$, and
\begin{equation}
\label{eq:exact_explicit_deflation}
P_k=I+U_k(D_k^{-1}-I)U_k\trans.
\end{equation}
Then $\widetilde S = P_k S$ has eigenvectors $u_i$ with
corresponding eigenvalues
\begin{equation}
\widetilde\lambda_i=
\begin{cases}
1, & i\leq k,\\
\lambda_i, & i>k.
\end{cases}
\end{equation}
\end{proposition}
In practice, the targeted eigenvectors are not known exactly.
Let $U_k\in\RR^{n\times k}$ have orthonormal columns that approximate the
desired invariant subspace. The matrix
\begin{equation}
\label{eq:deflation_coarse_matrix}
    C_k=U_k\trans S U_k,
\end{equation}
is SPD since $S$ is SPD and $U_k$ has full column rank. We
define the low-rank correction
\begin{equation}
\label{eq:approx_explicit_deflation}
    P_{U_k}
    =
    I+
    U_k
    \left(
        C_k^{-1}-I
    \right)
    U_k\trans .
\end{equation}
To examine its effect on the deflated operator $P_{U_k}S$, observe that
\begin{align}
    P_{U_k} S U_k
    =
    \left(
        I-U_kU_k\trans
        +U_kC_k^{-1}U_k\trans
    \right) SU_k
    =
    U_k+
    \left(
        I-U_kU_k\trans
    \right) SU_k.
\label{eq:deflation_invariance_residual}
\end{align}
Consequently, $U_k\trans P_{U_k}S U_k=I$, i.e., the Galerkin matrix
of $P_{U_k}S$ onto
$\range{U_k}$ is the identity.
More importantly,
from
\eqref{eq:deflation_invariance_residual}
it follows that
\begin{equation}
\label{eq:deflation_residual_bound}
    \norm{
        P_{U_k} S U_k - U_k
    }
    =
    \norm{
        \left(
            I-U_kU_k\trans
        \right)SU_k
    },
\end{equation}
which measures the invariance error of
$\range{U_k}$ under $S$.
If $\range{U_k}$ is an exact invariant subspace, then
  $  \left(
        I-U_kU_k\trans
    \right)SU_k=0$, and
    $P_{U_k} S U_k=U_k$.
Therefore, the corresponding eigenvalues are mapped exactly to one.
If the subspace is only approximately invariant,
the corresponding modes are approximately unit eigenmodes, with residual quantified by
\eqref{eq:deflation_residual_bound}.

With an SPD preconditioner $B=LL\trans$,
we apply the preceding construction to
the split-preconditioned matrix
$\bar S
    =
    L^{-1}SL\invt$,
which has the same eigenvalues as $B^{-1}S$.
Let $Z_k$ contain the camera components of the gauge vectors, which
approximate the low-energy modes of $S$, discussed in
Subsection~\ref{sec:gauge}. Under the split change of variables, these
vectors are mapped to $L\trans Z_k$. Assuming that $Z_k$ has full
column rank, let
$L\trans Z_k=W_kR_k$ be the thin QR factorization,
where $W_k$ has orthonormal columns and $R_k$ is nonsingular and upper
triangular. Applying the deflation to $\bar S$ gives
\begin{equation}
\label{eq:deflated_split_preconditioned_S}
    P_{W_k}\bar S
    =
    \left[
        I+
        W_k
        \left(
            C_k^{-1}-I_k
        \right)
        W_k\trans
    \right]
    L^{-1}SL\invt,
\end{equation}
where $    C_k=W_k\trans\bar S W_k$.
Let
$
    U_k
    =
    L\invt W_k
    =
    Z_kR_k^{-1}
$,
so
    $U_k\trans B U_k=I_k$ and
    $C_k
    =
    U_k\trans S U_k$.
The corresponding preconditioner for $S$ is
\begin{equation}
\label{eq:explicit_deflated_preconditioner}
    M^{-1}
    =
    L\invt P_{W_k}L^{-1}
    =
    B^{-1}
    +
    U_k
    \left(
        C_k^{-1}-I_k
    \right)
    U_k\trans.
\end{equation}
Indeed,
$L\trans(M^{-1}S)L\invt=P_{W_k}\bar S$, so
$M^{-1}S$ and $P_{W_k}\bar S$ are similar. Thus, the preceding
deflation analysis applies directly to $M^{-1}S$.

The preconditioner in
\eqref{eq:explicit_deflated_preconditioner} also admits a split form.
Let
$C_k=K_kK_k\trans$ be the Cholesky factorization, and
\(
    F_k
    =
    I-W_kW_k\trans
    +
    W_kK_k\invt W_k\trans
\). It follows that
\begin{equation}
    F_kF_k\trans
    =
    I-W_kW_k\trans
    +
    W_kC_k^{-1}W_k\trans
    =
    P_{W_k},
\end{equation}
since $W_k\trans W_k=I_k$.
Consequently,
$
M^{-1}
    =
    GG\trans$ with
    $G=L\invt F_k$.
The corresponding split-preconditioned matrix is
$
    G\trans S G
    =
    F_k\trans\bar S F_k
$.

\subsection{Implicit Deflation with CGNR}
\label{sec:implicit_deflation}
The second approach incorporates deflation into CG iterations
rather than into the preconditioner.
Assume that $S=A\trans A$ is SPD and that
$U_k\in\RR^{n\times k}$ has full column rank.
Define the coarse-space correction operator and residual
projector by
\begin{equation}
\label{eq:implicit_deflation_operators}
    T=U_k C_k\inv U_k\trans,
    \qquad
    P=I - ST,
\end{equation}
where $C_k=U_k\trans S U_k$.
The transpose projector,
$P\trans=I- T S$,
projects onto $\nullspace{U_k\trans S}$ along $\range{U_k}$ and
is an $S$-orthogonal projector. In particular,
\begin{equation}
    P S U_k=0,
    \qquad
    P\trans U_k=0,
    \qquad
    \RR^n
    =
    \range{U_k}
    \oplus_S
    \nullspace{U_k\trans S},
\end{equation}
where $\oplus_S$ denotes an $S$-orthogonal direct sum.
We have $PSP\trans=PS=SP\trans$.

The solution of $Sx=g$ with $g=A\trans b$ can therefore be split into a coarse component
and a component in its $S$-orthogonal complement,
i.e., $x=U_k u + P\trans y$,
where $U_ku$
is obtained from the Galerkin condition
$U_k\trans (S U_k u-  g) = 0$, so that
$U_k u = Tg$.
Using $PSU_k=0$, $y$ can be
obtained by solving 
\begin{equation}
\label{eq:sys-z}
    PS y =  P g,
\end{equation}
where $PS$ is SPSD, with
$\nullspace{PS}=\range{U_k}$.
The deflated system is consistent and
can be solved by CG. Although $y$ is not unique,
$P\trans y$ is so, since
$P\trans U_k=0$. Indeed, any solution $y$ gives
$    Sx
    =
    S Tg+ P Sy
    =
    S Tg+ P g
    =
    g$.
Thus, deflation solves the selected subspace through a coarse problem
and removes it from the Krylov space.

If $\range{U_k}$ is an invariant subspace associated
with the $k$ smallest eigenvalues of $S$, ordered as
$0<\lambda_1\leq\cdots\leq\lambda_n$, then
$    \lambda(PS)
    =
    \{0,\ldots,0,\lambda_{k+1},\ldots,\lambda_n\}$,
and the effective condition number is
$\kappa_{\mathrm{eff}}(PS)
    = {\lambda_n}/{\lambda_{k+1}}$.
For approximate gauge modes, $PSU_k=0$ still holds exactly,
but the remaining eigenvalues are not generally unchanged.
With an SPD preconditioner $M$, the analogous exact spectral
statement applies when $U_k$ spans the selected generalized
eigenvectors of $Sz=\mu Mz$; the relevant symmetric deflated
operator is $M^{-1/2}PSM^{-1/2}$.

For an arbitrary initial guess $x_{-1}$, first apply
the  correction
$x_0
    =
    x_{-1} + T z_{-1}$,
where $z_{-1}=A\trans(b-Ax_{-1})$,
so that $U_k\trans A\trans r_0=U_k\trans z_0=0$.
Thereafter, project preconditioned normal residuals into
$\nullspace{U_k\trans S}$ when constructing the search directions.
This realizes the deflated-CG approach~\cite{saad-defl} in
CGNR form.
Algorithm~\ref{alg:defl-cgnr} gives
the resulting method with
a fixed SPD preconditioner $M$.

\begin{algorithm}[h!]
\caption{Left-preconditioned Deflated-CGNR}
\label{alg:defl-cgnr}
\begin{algorithmic}[1]
\State Compute $C_k=U_k\trans A\trans AU_k$,
$r_{-1}=b-Ax_{-1}$, $z_{-1}=A\trans r_{-1}$
\State $x_0=x_{-1}+U_k C_k\inv U_k\trans z_{-1}$, $r_0=b-Ax_0$,
$z_0=A\trans r_0$
\State $u_0=M\inv z_0$,
$p_0=u_0-U_k C_k\inv U_k\trans A\trans A u_0$
\For{$j=0,1,\ldots$ until convergence}
    \State $w_j=Ap_j$
    \State $\alpha_j=(z_j, u_j) / \norm{w_j}_2^2$
    \State $x_{j+1}=x_j+\alpha_jp_j$
    \State $r_{j+1}=r_j-\alpha_jw_j$
    \State $z_{j+1}=A\trans r_{j+1}$
    \State $u_{j+1}=M\inv z_{j+1}$
    \State $\beta_j=(z_{j+1}, u_{j+1})/(z_{j}, u_{j})$
    \State $p_{j+1}=u_{j+1}-U_k C_k\inv U_k\trans A\trans A u_{j+1}
    +\beta_jp_j$
\EndFor
\end{algorithmic}
\end{algorithm}
In exact arithmetic, the iteration preserves
$U_k\trans z_j=0$,
$U_k\trans Sp_j=0$, and therefore
$z_j\trans P\trans M\inv z_j
=z_j\trans M^{-1} z_j$.
This explains why the usual PCG coefficients are retained.



\section{Implementation Details}
\label{sec:impl}
This section describes the implementation of the core
components for the setup of the reduced LS solver
and preconditioner that exploit the structure of BA problems.

\subsection{Structured MGS QR Factorization}
\label{sec:implementation_structured_qr}

For the damped case $\lambda>0$, we denote by $Q_{\mathrm{res}}$ the
top block of $\widehat Q$ in \eqref{eq:Qhat_update} corresponding to the
original residual rows and by $Q_{\mathrm{reg}}$ its regularization
block. For the undamped case $\lambda=0$, $Q_{\mathrm{res}}=Q$ and
$Q_{\mathrm{reg}}$ is absent.
Because MGS accesses and updates individual columns, the implementation
stores $J_p$ in compressed sparse column (CSC) format. Its numerical
data are copied, and this copy is overwritten in place by the entries
of $Q_{\mathrm{res}}$, leaving the original Jacobian unchanged. Since
the three columns within each point block have identical row support,
the MGS updates introduce no fill-in. Consequently,
$Q_{\mathrm{res}}$ retains the same stored sparsity pattern as $J_p$.
The zero rows of the augmented Jacobian $\widehat J_p$ in
\eqref{eq:hatmatrices} are not stored. Rather than explicitly appending
the regularization rows to $Q_{\mathrm{res}}$, the implementation
stores the two nonzero blocks of $\widehat Q$ separately:
$Q_{\mathrm{res}}$ in the CSC format and $Q_{\mathrm{reg}}$ as an array of
dense blocks. The corresponding triangular factor is
likewise stored as dense blocks. Both dense
arrays have shape $(n_p,3,3)$.

\subsection{Efficient Construction of the Block Diagonal}
\label{sec:implementation_block_diagonal}

To construct the $9\times9$ diagonal camera blocks of $S_\lambda$, we use
$S_\lambda
=
J_c\trans J_c
+
\lambda D_c
-
J_c\trans Q_{\mathrm{res}} Q_{\mathrm{res}}\trans J_c$,
which follows from the Schur complement expression
\eqref{eq:damped_schur} and the block structure of
$\widehat J_c$ in \eqref{eq:hatmatrices}.
Explicitly computing $S_\lambda$ is undesirable
because it contains substantial fill-in.
Forming the intermediate matrix $Q_{\mathrm{res}}\trans J_c$
also requires additional storage.
For each observation of point $j$ by camera $i$,
denote by
$X_{ij}\in\RR^{2\times3}$ and
$Y_{ij}\in\RR^{2\times9}$
the corresponding blocks of $Q_{\mathrm{res}}$ and $J_c$, respectively.
It turns out that the diagonal blocks of
$S_\lambda$, denoted by $M_i$, can be accumulated directly from
$X_{ij}$ and $Y_{ij}$.
The $i$th diagonal block of the first two terms,
$J_c\trans J_c+\lambda D_c$, is simply
$
\sum_{j:(i,j)\in\Omega}
Y_{ij}\trans Y_{ij}
+
\lambda(D_c)_{ii}$.
To treat the last term,
define $K=Q_{\mathrm{res}}\trans J_c$, so
$(K\trans K)_{ii}
=
\sum_{j:(i,j)\in\Omega}
K_{ji}\trans K_{ji}$, where each $K_{ji} \in \RR^{3\times9}$.
If every
camera-point pair $(i,j)$ corresponds to \emph{at most one observation},
we have
$K_{ji}
=
X_{ij}\trans Y_{ij}$.
Combining these terms yields
$M_i
=
\lambda(D_c)_{ii}
+
\sum_{j:(i,j)\in\Omega}
\left(
Y_{ij}\trans Y_{ij}
-
Y_{ij}\trans X_{ij}X_{ij}\trans Y_{ij}
\right)$.
Each observation contributes 
directly to the
diagonal block associated with its camera index.
We first convert $J_c$ and
$Q_{\mathrm{res}}$ into the CSR format because the
construction proceeds by row observation blocks.
For efficiency, contributions from multiple observations are
computed in chunks using batched operations. Since a chunk may contain
multiple observations associated with the same camera index, the accumulation
must correctly handle repeated camera indices.
Finally,
the diagonal blocks are stored as an array of dense matrices of the shape
$(n_c,9,9)$.
%
We note that the uniqueness assumption above
is
important. If there exist multiple observations with the same
camera-point pair $(i,j)$, let
$
\Omega_{ij}
=
\{u:(i(u),j(u))=(i,j)\}
$,
where $u$ is the observation index
and $(i(u),j(u))$ is the camera-point
pair.
Then, we can write
$
K_{ji}
=
\sum_{u\in\Omega_{ij}}
X_u\trans Y_u
$,
and the individual contributions
 cannot be accumulated
independently because this would omit cross terms between the repeated
observations. In that case, the contributions must first be grouped by
camera-point pair.

The data sets used in this work contain no
repeated camera-point pairs. Since the visibility pattern remains fixed
throughout the nonlinear iteration, this property can be checked once  rather than during every preconditioner
construction.

\begingroup
\setlength{\abovecaptionskip}{5pt}
\setlength{\belowcaptionskip}{0pt}
\setlength{\textfloatsep}{12pt plus 2pt minus 2pt}
\setlength{\intextsep}{8pt plus 2pt minus 2pt}
\setlength{\floatsep}{8pt plus 2pt minus 2pt}
\renewcommand{\arraystretch}{0.92}

\section{Numerical Experiments}\label{sec:experiment}
The experiments were run on the Dane cluster at
Lawrence Livermore National Laboratory. Each node has two
Intel Xeon Platinum 8480+ processors and 256 GB of memory.
Our Python implementation uses JAX for computational kernels on the CPU
backend. Each run uses one Python process with four threads for BLAS and
OpenMP. We used Python 3.13.2, NumPy 2.4.6, SciPy 1.17.1,
JAX/JAXlib 0.10.2, and Numba 0.68.0.

We evaluate the methods on all 98
BAL problems~\cite{balwebsite,1888028.1888032}, which include 31 Ladybug
(49--1,723 cameras), 14 Trafalgar (21--257 cameras), 16 Dubrovnik (16--356 cameras),
29 Venice (52--1,778 cameras), and eight Final (93--13,682 cameras) problems.
Ladybug consists of images captured at regular intervals by a
vehicle-mounted Ladybug camera and matched using temporal order and GPS
information. The other families use community photographs downloaded from Flickr
and matched by the
\emph{``Building Rome in a Day''} system.
For these Flickr collections, the images were partitioned into skeletal sets, forming sparse reconstruction cores, and leaf images. This skeletal and leaf decomposition applies to the Flickr collections, not to Ladybug.
Final problems were obtained after adding leaf images to the skeletal reconstructions through camera resectioning followed by triangulation of the remaining 3D points.

\subsection{Experimental Setup}
\label{sec:experiment_protocol}
For each problem, we generate a reference nonlinear trajectory using
SciPy's TRF method with reduced block-Jacobi
preconditioned CGNR (BJ-CGNR) for the linear subproblems.
We use the supplied initial parameters, Jacobian-column scaling,
and double-precision Jacobians computed by JAX automatic differentiation (AD).
The nonlinear stopping tolerances are
$\mathtt{ftol}=10^{-4}$ for relative cost reduction and
$\mathtt{xtol}=10^{-6}$ for step-size convergence.
The gradient tolerance is retained at the default,
$\mathtt{gtol}=10^{-8}$.
Each linear solver call saves the Jacobian, right-hand side,
damping, iterate, and scaling.
The three linear-solver configurations are replayed on the same saved
systems to isolate their effects on linear convergence and runtime;
nonlinear convergence and runtime are not compared.

We report base damping $\delta_0=10^{-4}$. TRF also adds dynamic
regularization, so the actual augmented matrix for saved system $j$ is
$\mathcal A_j=[J_{d,j}\trans, \delta_j I]\trans$,
with $J_{d,j}=J_jT_j$ for diagonal scaling $T_j$ and $\delta_j\geq\delta_0$.
Let $b_j$ be the saved right-hand side and $y_j$ the recovered full step
in scaled coordinates, with recovered residual
$\rho_j=[b_j\trans\;\;0\trans]\trans-\mathcal A_jy_j$.
Each replayed linear system must satisfy
\begin{equation}\label{eq:experiment_stopping_metric}
    \eta_j=\frac{\norm{\mathcal A_j\trans\rho_j}_2}
                    {\norm{J_{d,j}}_F\,\norm{\rho_j}_2}
    \leq\tau,\qquad \tau=10^{-10}.
\end{equation}
With nine variables per camera and three per 3D point, point elimination
reduces each linear system from $9n_c+3n_p$ unknowns to $9n_c$.
After point recovery, the reduced residual norm and normal-residual
norm equal their corresponding full augmented-system norms in exact arithmetic.
Each replayed system has a maximum number of iterations of $3\times 9n_c$.
Every reported solve satisfies the prescribed normal-residual tolerance without
reaching the iteration budget.

The linear LS solves use the implicit QR-reduced operator and zero
initial guesses.
Point recovery uses the formula following~\eqref{eq:damped_reduced_ls}.
The subscripts $B,D,C$ denote the three methods
BJ-CGNR, block-Jacobi preconditioned CGNR with explicit gauge deflation
(BJ+D-CGNR), and
block-Jacobi preconditioned DCGNR (BJ-DCGNR).
For each problem, $K_B,K_D,K_C$ denote the total linear iteration counts
over its $N$ saved systems, and $T_B,T_D,T_C$ denote the corresponding
total replay times.
The total time includes LS system reduction, preconditioner and coarse-space setup, iterations,
and point recovery.

In the tables in this section,
each row compares the same $N$ systems.
The iteration and time groups each give percentage reductions
$\Delta_D=100(1-X_D/X_B)$ and $\Delta_C=100(1-X_C/X_B)$,
with $X=K$ or $T$, respectively. Negative values indicate increases.

\subsection{Results for Flickr Datasets}
\label{sec:experiment_phototourism}
Tables~\ref{tab:deflation_trafalgar}--\ref{tab:deflation_final} give iterations
and total times. Both gauge deflation methods reduce total linear iterations
and total replay time relative to BJ-CGNR for every Trafalgar, Dubrovnik,
Venice, and Final problem.

For BJ+D-CGNR and DCGNR, the per-problem
iteration reductions
compared to BJ-CGNR
are, respectively, $35.3\%$--$57.9\%$ and $35.6\%$--$57.9\%$ in
Trafalgar, $31.4\%$--$66.1\%$ and $31.8\%$--$66.2\%$ in Dubrovnik,
$21.3\%$--$72.3\%$ and $24.3\%$--$72.4\%$ in Venice, and
$12.2\%$--$58.5\%$ and $13.6\%$--$58.8\%$ in Final.
The corresponding total linear solve time reductions, including setup, are
$30.8\%$--$50.2\%$ and $31.6\%$--$49.9\%$ in Trafalgar,
$29.5\%$--$64.4\%$ and $25.2\%$--$63.5\%$ in Dubrovnik,
$20.5\%$--$62.8\%$ and $20.6\%$--$59.6\%$ in Venice, and
$10.9\%$--$55.8\%$ and $15.4\%$--$54.3\%$ in Final.

\begin{table}[!htb]
    \centering\fontsize{8.5}{10}\selectfont
    \setlength{\tabcolsep}{2.5pt}
\begin{tabular}{rrr|rrrrr|rrrrr}
\hline
 & & & \multicolumn{5}{c|}{Iterations} & \multicolumn{5}{c}{Total time (s)} \\
\cline{4-13}
$n_c$ & $n_p$ & $N$ & $K_B$ & $K_D$ & $K_C$ & $\Delta_D$ & $\Delta_C$ & $T_B$ & $T_D$ & $T_C$ & $\Delta_D$ & $\Delta_C$ \\
\hline
21 & 11,315 & 4 & 496 & 209 & 209 & 57.9 & 57.9 & 1.7 & 1.1 & 1.1 & 36.1 & 38.0 \\
39 & 18,060 & 6 & 1138 & 518 & 514 & 54.5 & 54.8 & 6.2 & 3.5 & 3.7 & 43.4 & 40.4 \\
50 & 20,431 & 9 & 2048 & 902 & 894 & 56.0 & 56.3 & 13.1 & 6.8 & 6.9 & 48.3 & 47.4 \\
126 & 40,037 & 10 & 8059 & 3866 & 3830 & 52.0 & 52.5 & 102.4 & 51.0 & 51.3 & 50.2 & 49.9 \\
138 & 44,033 & 11 & 8893 & 4558 & 4494 & 48.7 & 49.5 & 125.2 & 66.5 & 67.3 & 46.9 & 46.3 \\
161 & 48,126 & 12 & 9479 & 5679 & 5567 & 40.1 & 41.3 & 154.7 & 90.2 & 95.8 & 41.7 & 38.0 \\
170 & 49,267 & 12 & 11836 & 6915 & 6853 & 41.6 & 42.1 & 190.2 & 111.8 & 118.5 & 41.2 & 37.7 \\
174 & 50,489 & 11 & 12731 & 7143 & 7060 & 43.9 & 44.5 & 203.9 & 118.1 & 118.4 & 42.1 & 41.9 \\
193 & 53,101 & 13 & 14763 & 8491 & 8427 & 42.5 & 42.9 & 251.2 & 155.5 & 149.0 & 38.1 & 40.7 \\
201 & 54,427 & 18 & 24787 & 13549 & 13264 & 45.3 & 46.5 & 428.8 & 237.6 & 235.1 & 44.6 & 45.2 \\
206 & 54,562 & 7 & 7294 & 4394 & 4346 & 39.8 & 40.4 & 126.0 & 77.8 & 79.4 & 38.2 & 37.0 \\
215 & 55,910 & 8 & 11314 & 6095 & 5990 & 46.1 & 47.1 & 198.9 & 109.6 & 108.5 & 44.9 & 45.5 \\
225 & 57,665 & 12 & 15777 & 10058 & 9971 & 36.2 & 36.8 & 283.8 & 196.5 & 194.1 & 30.8 & 31.6 \\
257 & 65,132 & 10 & 10523 & 6810 & 6776 & 35.3 & 35.6 & 207.9 & 138.1 & 138.4 & 33.6 & 33.4 \\
\hline
\end{tabular}

    \caption{Trafalgar.
    $K$ denotes the total linear iteration count and $T$ the total time
    in seconds.
    $\Delta_D,\Delta_C$ give percentage reductions relative to BJ-CGNR.}
    \label{tab:deflation_trafalgar}
\end{table}
\begin{table}[!htb]
    \centering\fontsize{8.5}{10}\selectfont
    \setlength{\tabcolsep}{2.5pt}
\begin{tabular}{rrr|rrrrr|rrrrr}
\hline
 & & & \multicolumn{5}{c|}{Iterations} & \multicolumn{5}{c}{Total time (s)} \\
\cline{4-13}
$n_c$ & $n_p$ & $N$ & $K_B$ & $K_D$ & $K_C$ & $\Delta_D$ & $\Delta_C$ & $T_B$ & $T_D$ & $T_C$ & $\Delta_D$ & $\Delta_C$ \\
\hline
16 & 22,106 & 6 & 335 & 148 & 148 & 55.8 & 55.8 & 3.1 & 2.1 & 2.3 & 31.2 & 25.2 \\
88 & 64,298 & 11 & 2008 & 695 & 695 & 65.4 & 65.4 & 63.7 & 27.0 & 28.8 & 57.6 & 54.7 \\
135 & 90,642 & 7 & 1414 & 659 & 658 & 53.4 & 53.5 & 64.2 & 34.2 & 37.4 & 46.7 & 41.7 \\
142 & 93,602 & 15 & 4515 & 1662 & 1659 & 63.2 & 63.3 & 217.6 & 89.9 & 89.8 & 58.7 & 58.7 \\
150 & 95,821 & 9 & 2845 & 1078 & 1074 & 62.1 & 62.2 & 130.8 & 55.5 & 57.3 & 57.6 & 56.2 \\
161 & 103,832 & 7 & 2288 & 1170 & 1171 & 48.9 & 48.8 & 110.1 & 64.8 & 62.6 & 41.1 & 43.1 \\
173 & 111,908 & 7 & 2331 & 1444 & 1447 & 38.1 & 37.9 & 122.3 & 78.9 & 81.8 & 35.5 & 33.1 \\
182 & 116,770 & 23 & 16056 & 5440 & 5430 & 66.1 & 66.2 & 865.0 & 308.0 & 315.6 & 64.4 & 63.5 \\
202 & 132,796 & 15 & 7867 & 4068 & 4058 & 48.3 & 48.4 & 479.9 & 258.3 & 262.4 & 46.2 & 45.3 \\
237 & 154,414 & 21 & 10020 & 5650 & 5655 & 43.6 & 43.6 & 711.4 & 411.6 & 444.8 & 42.1 & 37.5 \\
253 & 163,691 & 8 & 4562 & 2315 & 2314 & 49.3 & 49.3 & 332.6 & 177.3 & 179.7 & 46.7 & 46.0 \\
262 & 169,354 & 13 & 6974 & 4252 & 4254 & 39.0 & 39.0 & 526.1 & 349.2 & 338.8 & 33.6 & 35.6 \\
273 & 176,305 & 12 & 6760 & 4355 & 4349 & 35.6 & 35.7 & 518.7 & 345.9 & 350.0 & 33.3 & 32.5 \\
287 & 182,023 & 6 & 4109 & 2506 & 2502 & 39.0 & 39.1 & 328.7 & 203.7 & 219.1 & 38.0 & 33.4 \\
308 & 195,089 & 9 & 5910 & 4054 & 4028 & 31.4 & 31.8 & 500.7 & 353.2 & 355.7 & 29.5 & 29.0 \\
356 & 226,730 & 19 & 15126 & 8588 & 8585 & 43.2 & 43.2 & 1532 & 912.0 & 904.8 & 40.5 & 40.9 \\
\hline
\end{tabular}

    \caption{Dubrovnik. Settings and column definitions follow
    Table~\ref{tab:deflation_trafalgar}.}
    \label{tab:deflation_dubrovnik}
\end{table}

For the largest Venice problem with 1,778 cameras,
BJ-CGNR, BJ+D-CGNR, and BJ-DCGNR
require
44,256, 33,284, and 32,773 iterations over 28 LS problem solves, respectively.
Relative to BJ-CGNR, BJ+D-CGNR and DCGNR reduce the number of iterations
by $24.8\%$ and $25.9\%$, respectively, and total time by $23.6\%$ and $25.8\%$.
\begin{table}[!htb]
    \centering\fontsize{8.5}{10}\selectfont
    \setlength{\tabcolsep}{2.5pt}
\begin{tabular}{rrr|rrrrr|rrrrr}
\hline
 & & & \multicolumn{5}{c|}{Iterations} & \multicolumn{5}{c}{Total time (s)} \\
\cline{4-13}
$n_c$ & $n_p$ & $N$ & $K_B$ & $K_D$ & $K_C$ & $\Delta_D$ & $\Delta_C$ & $T_B$ & $T_D$ & $T_C$ & $\Delta_D$ & $\Delta_C$ \\
\hline
52 & 64,053 & 40 & 4976 & 1380 & 1371 & 72.3 & 72.4 & 148.0 & 58.9 & 65.1 & 60.2 & 56.0 \\
89 & 110,973 & 16 & 2692 & 752 & 755 & 72.1 & 72.0 & 131.3 & 48.8 & 53.0 & 62.8 & 59.6 \\
245 & 198,739 & 28 & 5924 & 2803 & 2659 & 52.7 & 55.1 & 548.4 & 307.7 & 292.8 & 43.9 & 46.6 \\
427 & 310,384 & 16 & 8594 & 4126 & 4054 & 52.0 & 52.8 & 1697 & 905.5 & 887.5 & 46.6 & 47.7 \\
744 & 543,562 & 25 & 12427 & 6336 & 6290 & 49.0 & 49.4 & 4876 & 2498 & 2614 & 48.8 & 46.4 \\
951 & 708,276 & 19 & 14922 & 8958 & 8948 & 40.0 & 40.0 & 6846 & 4150 & 4212 & 39.4 & 38.5 \\
1,102 & 780,462 & 13 & 10950 & 7384 & 7304 & 32.6 & 33.3 & 5464 & 3646 & 3624 & 33.3 & 33.7 \\
1,158 & 802,917 & 25 & 21737 & 15591 & 15338 & 28.3 & 29.4 & 10901 & 7985 & 7827 & 26.7 & 28.2 \\
1,184 & 816,583 & 26 & 17271 & 11804 & 11777 & 31.7 & 31.8 & 8752 & 6058 & 6155 & 30.8 & 29.7 \\
1,238 & 843,534 & 10 & 7920 & 5060 & 5022 & 36.1 & 36.6 & 4111 & 2715 & 2686 & 33.9 & 34.7 \\
1,288 & 866,452 & 20 & 22420 & 11071 & 10967 & 50.6 & 51.1 & 11692 & 6101 & 5882 & 47.8 & 49.7 \\
1,350 & 894,716 & 14 & 17175 & 8861 & 8775 & 48.4 & 48.9 & 9140 & 4900 & 5088 & 46.4 & 44.3 \\
1,408 & 912,229 & 12 & 13956 & 7028 & 6965 & 49.6 & 50.1 & 7901 & 3990 & 4155 & 49.5 & 47.4 \\
1,425 & 916,895 & 11 & 10972 & 5818 & 5752 & 47.0 & 47.6 & 6053 & 3366 & 3318 & 44.4 & 45.2 \\
1,473 & 930,345 & 12 & 13026 & 7644 & 7618 & 41.3 & 41.5 & 7683 & 4431 & 4412 & 42.3 & 42.6 \\
1,490 & 935,273 & 11 & 11528 & 6756 & 6740 & 41.4 & 41.5 & 6447 & 3845 & 3801 & 40.4 & 41.0 \\
1,521 & 939,551 & 15 & 17653 & 9587 & 9554 & 45.7 & 45.9 & 9980 & 5462 & 5543 & 45.3 & 44.5 \\
1,544 & 942,409 & 13 & 13692 & 8705 & 8577 & 36.4 & 37.4 & 7599 & 4976 & 5162 & 34.5 & 32.1 \\
1,638 & 976,803 & 62 & 113185 & 89081 & 85502 & 21.3 & 24.5 & 68134 & 54151 & 51686 & 20.5 & 24.1 \\
1,666 & 983,911 & 24 & 36683 & 26480 & 25941 & 27.8 & 29.3 & 21692 & 15673 & 15523 & 27.7 & 28.4 \\
1,672 & 986,962 & 29 & 38143 & 27708 & 27013 & 27.4 & 29.2 & 22205 & 17343 & 17131 & 21.9 & 22.8 \\
1,681 & 983,415 & 16 & 24969 & 18347 & 17988 & 26.5 & 28.0 & 15104 & 10940 & 10539 & 27.6 & 30.2 \\
1,682 & 983,268 & 31 & 57785 & 38514 & 37557 & 33.3 & 35.0 & 34887 & 22920 & 22256 & 34.3 & 36.2 \\
1,684 & 983,269 & 35 & 60295 & 44977 & 43935 & 25.4 & 27.1 & 35818 & 27452 & 26436 & 23.4 & 26.2 \\
1,695 & 984,689 & 25 & 34861 & 26960 & 26398 & 22.7 & 24.3 & 20418 & 15846 & 16053 & 22.4 & 21.4 \\
1,696 & 984,816 & 19 & 26225 & 18879 & 18543 & 28.0 & 29.3 & 15882 & 11227 & 11088 & 29.3 & 30.2 \\
1,706 & 985,529 & 15 & 19412 & 14481 & 14286 & 25.4 & 26.4 & 11540 & 8533 & 8599 & 26.1 & 25.5 \\
1,776 & 993,909 & 29 & 44755 & 34200 & 33614 & 23.6 & 24.9 & 26168 & 20699 & 20765 & 20.9 & 20.6 \\
1,778 & 993,923 & 28 & 44256 & 33284 & 32773 & 24.8 & 25.9 & 26215 & 20036 & 19462 & 23.6 & 25.8 \\
\hline
\end{tabular}

    \caption{Venice. Settings and column definitions follow
    Table~\ref{tab:deflation_trafalgar}.}
    \label{tab:deflation_venice}
\end{table}
The largest Final problem has 13,682 cameras and 4,456,117 points:
point elimination reduces 13,491,489 variables to 123,138 camera unknowns.
Its 59 LS problem solves take 83,408, 73,253, and 72,095 iterations for BJ-CGNR, BJ+D-CGNR, and BJ-DCGNR, respectively.
BJ+D-CGNR and DCGNR reduce iterations by $12.2\%$ and $13.6\%$,
and total time by $15.4\%$ and $20.6\%$.
\begin{table}[!htb]
    \centering\fontsize{8.5}{10}\selectfont
    \setlength{\tabcolsep}{2.5pt}
\begin{tabular}{rrr|rrrrr|rrrrr}
\hline
 & & & \multicolumn{5}{c|}{Iterations} & \multicolumn{5}{c}{Total time (s)} \\
\cline{4-13}
$n_c$ & $n_p$ & $N$ & $K_B$ & $K_D$ & $K_C$ & $\Delta_D$ & $\Delta_C$ & $T_B$ & $T_D$ & $T_C$ & $\Delta_D$ & $\Delta_C$ \\
\hline
93 & 61,203 & 3 & 278 & 160 & 159 & 42.4 & 42.8 & 8.2 & 5.9 & 5.8 & 28.3 & 29.7 \\
394 & 100,368 & 10 & 2997 & 2078 & 2079 & 30.7 & 30.6 & 136.5 & 104.6 & 102.0 & 23.4 & 25.3 \\
871 & 527,480 & 19 & 9099 & 5738 & 5700 & 36.9 & 37.4 & 3154 & 2077 & 2091 & 34.1 & 33.7 \\
961 & 187,103 & 12 & 4118 & 1707 & 1696 & 58.5 & 58.8 & 549.6 & 243.0 & 251.2 & 55.8 & 54.3 \\
1,936 & 649,673 & 5 & 830 & 435 & 435 & 47.6 & 47.6 & 519.8 & 299.8 & 324.8 & 42.3 & 37.5 \\
3,068 & 310,854 & 68 & 128015 & 108795 & 105699 & 15.0 & 17.4 & 27067 & 24114 & 22905 & 10.9 & 15.4 \\
4,585 & 1,324,582 & 18 & 38856 & 25673 & 25685 & 33.9 & 33.9 & 39648 & 26441 & 26953 & 33.3 & 32.0 \\
13,682 & 4,456,117 & 59 & 83408 & 73253 & 72095 & 12.2 & 13.6 & 313307 & 265108 & 248862 & 15.4 & 20.6 \\
\hline
\end{tabular}

    \caption{Final. Settings and column definitions follow
    Table~\ref{tab:deflation_trafalgar}.}
    \label{tab:deflation_final}
\end{table}

DCGNR generally takes similar or fewer iterations than explicit deflation
and has cheaper setup, but is not uniformly faster overall. For the largest
Final problem, setup takes 457.5, 1,649.8, and 556.9 seconds for
BJ-CGNR, BJ+D-CGNR, and BJ-DCGNR, respectively;
iteration cost still dominates.

\subsection{Ladybug: benefits and limitations}
\label{sec:experiment_ladybug}
Table~\ref{tab:deflation_ladybug} reports Ladybug's iterations and total times.
For the eight smallest problems (with 49--539 cameras), BJ+D-CGNR and BJ-DCGNR
reduce the number of iterations by $33.4\%$--$64.5\%$ and $33.4\%$--$64.7\%$, respectively.
The corresponding total-time reductions are $26.5\%$--$59.5\%$ and
$28.5\%$--$59.9\%$.
On larger problems, both deflation
methods have mixed gains, without a monotone dependence on size.
For the 1,514-camera problem, BJ+D-CGNR increases iterations and total time by
$2.3\%$ and $2.0\%$, respectively; BJ-DCGNR increases them by $2.4\%$ and $2.9\%$.
For the 1,723-camera problem, BJ+D-CGNR reduces them by $5.1\%$ and $2.6\%$;
BJ-DCGNR reduces iterations by $5.3\%$ but increases the time by $2.1\%$.
The iteration savings can be too small to offset additional setup and
application costs.
\begin{table}[!htb]
    \centering\fontsize{8.5}{10}\selectfont
    \setlength{\tabcolsep}{2.5pt}
\begin{tabular}{rrr|rrrrr|rrrrr}
\hline
 & & & \multicolumn{5}{c|}{Iterations} & \multicolumn{5}{c}{Total time (s)} \\
\cline{4-13}
$n_c$ & $n_p$ & $N$ & $K_B$ & $K_D$ & $K_C$ & $\Delta_D$ & $\Delta_C$ & $T_B$ & $T_D$ & $T_C$ & $\Delta_D$ & $\Delta_C$ \\
\hline
49 & 7,776 & 19 & 5830 & 2173 & 2165 & 62.7 & 62.9 & 14.5 & 6.9 & 6.6 & 52.2 & 54.2 \\
73 & 11,032 & 6 & 2003 & 961 & 959 & 52.0 & 52.1 & 7.2 & 3.9 & 3.9 & 46.1 & 45.7 \\
138 & 19,878 & 14 & 6937 & 2460 & 2451 & 64.5 & 64.7 & 49.6 & 20.1 & 19.9 & 59.5 & 59.9 \\
318 & 41,628 & 6 & 2225 & 1452 & 1410 & 34.7 & 36.6 & 35.5 & 24.4 & 25.4 & 31.4 & 28.5 \\
372 & 47,423 & 8 & 2984 & 1807 & 1770 & 39.4 & 40.7 & 57.5 & 34.6 & 37.3 & 39.7 & 35.0 \\
412 & 52,215 & 29 & 18158 & 7608 & 7545 & 58.1 & 58.4 & 357.8 & 169.2 & 162.6 & 52.7 & 54.5 \\
460 & 56,811 & 10 & 5642 & 2572 & 2565 & 54.4 & 54.5 & 121.3 & 59.0 & 59.7 & 51.4 & 50.8 \\
539 & 65,220 & 7 & 5000 & 3331 & 3328 & 33.4 & 33.4 & 123.1 & 90.5 & 85.3 & 26.5 & 30.8 \\
598 & 69,218 & 12 & 11114 & 10308 & 11398 & 7.3 & -2.6 & 300.2 & 278.9 & 314.3 & 7.1 & -4.7 \\
646 & 73,584 & 14 & 13603 & 12544 & 13241 & 7.8 & 2.7 & 396.7 & 366.2 & 387.5 & 7.7 & 2.3 \\
707 & 78,455 & 12 & 17930 & 16841 & 18768 & 6.1 & -4.7 & 550.8 & 557.2 & 581.9 & -1.2 & -5.7 \\
783 & 84,444 & 10 & 11507 & 10038 & 9961 & 12.8 & 13.4 & 385.1 & 338.1 & 361.3 & 12.2 & 6.2 \\
810 & 88,814 & 20 & 23659 & 17327 & 17248 & 26.8 & 27.1 & 826.4 & 616.0 & 613.6 & 25.5 & 25.7 \\
856 & 93,344 & 10 & 13754 & 12514 & 12662 & 9.0 & 7.9 & 511.2 & 493.1 & 471.6 & 3.5 & 7.8 \\
885 & 97,473 & 12 & 14593 & 13441 & 13686 & 7.9 & 6.2 & 596.4 & 527.1 & 534.0 & 11.6 & 10.5 \\
931 & 102,699 & 13 & 18561 & 16997 & 17696 & 8.4 & 4.7 & 747.7 & 693.3 & 724.8 & 7.3 & 3.1 \\
969 & 105,826 & 12 & 17020 & 15824 & 16385 & 7.0 & 3.7 & 752.4 & 668.4 & 696.3 & 11.2 & 7.5 \\
1,031 & 110,968 & 13 & 15478 & 14774 & 15045 & 4.5 & 2.8 & 690.8 & 661.5 & 680.8 & 4.2 & 1.4 \\
1,064 & 113,655 & 16 & 14527 & 14010 & 14363 & 3.6 & 1.1 & 698.0 & 642.5 & 663.9 & 8.0 & 4.9 \\
1,118 & 118,384 & 10 & 22173 & 21040 & 21163 & 5.1 & 4.6 & 1034 & 988.3 & 1007 & 4.4 & 2.6 \\
1,152 & 122,269 & 20 & 47461 & 45853 & 45629 & 3.4 & 3.9 & 2319 & 2217 & 2223 & 4.4 & 4.1 \\
1,197 & 126,327 & 29 & 22532 & 22241 & 22151 & 1.3 & 1.7 & 1140 & 1149 & 1153 & -0.8 & -1.1 \\
1,235 & 129,634 & 14 & 19667 & 19199 & 19254 & 2.4 & 2.1 & 1061 & 990.7 & 1002 & 6.7 & 5.6 \\
1,266 & 132,593 & 46 & 73681 & 73183 & 73038 & 0.7 & 0.9 & 3863 & 3915 & 4093 & -1.3 & -6.0 \\
1,340 & 137,079 & 8 & 17005 & 16710 & 16750 & 1.7 & 1.5 & 972.6 & 924.2 & 968.0 & 5.0 & 0.5 \\
1,469 & 145,199 & 8 & 19443 & 18968 & 18886 & 2.4 & 2.9 & 1172 & 1092 & 1095 & 6.8 & 6.6 \\
1,514 & 147,317 & 13 & 15767 & 16130 & 16151 & -2.3 & -2.4 & 933.3 & 952.1 & 960.8 & -2.0 & -2.9 \\
1,587 & 150,845 & 15 & 18650 & 18329 & 18320 & 1.7 & 1.8 & 1125 & 1107 & 1183 & 1.7 & -5.1 \\
1,642 & 153,820 & 17 & 17130 & 17346 & 17131 & -1.3 & -0.0 & 1046 & 1129 & 1072 & -8.0 & -2.5 \\
1,695 & 155,710 & 14 & 12357 & 12852 & 12741 & -4.0 & -3.1 & 761.9 & 802.9 & 796.0 & -5.4 & -4.5 \\
1,723 & 156,502 & 20 & 13247 & 12569 & 12544 & 5.1 & 5.3 & 826.6 & 805.3 & 843.9 & 2.6 & -2.1 \\
\hline
\end{tabular}

    \caption{Ladybug at $\delta_0=10^{-4}$ and $\tau=10^{-10}$.
    Definitions follow Table~\ref{tab:deflation_trafalgar};
    negative reductions indicate more iterations or longer time.}
    \label{tab:deflation_ladybug}
\end{table}

A possible explanation concerns modes outside the global gauge space.
The gauge modes correspond to global translation, rotation,
and uniform scaling. Block-Jacobi preconditioning neglects couplings
between camera blocks. Ladybug's sequential acquisition
may yield weakly connected trajectory segments whose relative deformations
are poorly constrained. Such local low-energy modes may not lie in the
global gauge space and could limit the benefit of
gauge mode deflation. This interpretation remains
a hypothesis: acquisition, connectivity, and problem size are confounded,
and the present results do not identify the slow modes.
Future work will examine camera connectivity and the low-energy modes of
the preconditioned reduced system to guide enrichment of the coarse space
with local or adaptively selected eigenmodes.
\FloatBarrier
\endgroup

\section{Conclusion}
\label{sec:conclusion}
We developed a reduced least-squares framework for damped and undamped
linear subproblems in bundle adjustment and established its equivalence
to the Schur-complement formulation through the reduced normal equations.
Structured QR factorization and direct construction of the camera diagonal
blocks exploit the block structure of the BA Jacobian to eliminate point
variables and set up block-Jacobi preconditioning without assembling the
Schur complement or large intermediate matrix products.

The camera components of the seven analytically derived gauge directions
provide a coarse space for the reduced system without
expensive numerical eigenvector
computations. We incorporated this space through an explicit low-rank
correction to block-Jacobi preconditioning and through preconditioned
deflated CGNR.

Comparisons on all 98 BAL problems use identical saved linear systems
and a common normal-residual tolerance. Both gauge deflation methods
reduce iterations and measured total linear-solver time
for every Trafalgar, Dubrovnik, Venice, and Final problem.
Both methods also benefit the eight smallest Ladybug problems, while
larger Ladybug problems show mixed gains. DCGNR has lower setup costs
than explicit deflation but is not uniformly faster overall.
These results demonstrate both the benefits and the limitations of
using the global gauge space for deflation.

Future work will examine camera connectivity and the low-energy spectrum
of the preconditioned reduced system, including alignment of slow eigenmodes
with the gauge space. These diagnostics can guide local or adaptive
coarse-space enrichment and aggregation-based multilevel methods.

\section*{Acknowledgments}
The second author benefited from discussions with Paul Huang and Yuze Du at the University of Delaware.
\appendix

\section{Rotation Parameterization and Exponential Map}
\label{app:rotation_parameterization}
For a nonzero axis-angle rotation vector $\omega \in \RR^3$, let
$\theta = \norm{\omega}$ and
$a = {\omega}/{\theta}$,
where $\theta$ is the rotation angle and $a$ is the unit rotation axis.
For a vector $v \in \RR^3$, Rodrigues' rotation formula gives
\begin{equation}
\label{eq:rodrigues}
v_{\mathrm{rot}}
=
\cos\theta\, v
+
\sin\theta\, (a \times v)
+
(1-\cos\theta)(a \cdot v)a.
\end{equation}
The skew-symmetric cross-product matrix associated with
$a\trans = (a_x, a_y, a_z)$ is
\begin{equation}
\crmat{a}
=
\begin{bmatrix}
0 & -a_z & a_y \\
a_z & 0 & -a_x \\
-a_y & a_x & 0
\end{bmatrix},
\end{equation}
which satisfies
$\crmat{a}v = a \times v$.
Using the identity
\begin{equation}
\crmat{a}^2v
=
a \times (a \times v)
=
a(a\cdot v)-v,
\end{equation}
Rodrigues' formula~\eqref{eq:rodrigues} can be written as
\begin{equation}
v_{\mathrm{rot}}
=
\left(
I
+
\sin\theta\,\crmat{a}
+
(1-\cos\theta)\crmat{a}^2
\right)v.
\end{equation}
Hence, the corresponding rotation matrix is
\begin{equation}
\label{eq:rotation_matrix}
R(\omega)
=
I
+
\sin\theta\,\crmat{a}
+
(1-\cos\theta)\crmat{a}^2.
\end{equation}
To see the connection with the matrix exponential, since
$\norm{a}=1$ and
$\crmat{a}^3 = -\crmat{a}$,
it follows that
\begin{equation}
\crmat{a}^{2k+1} = (-1)^k\crmat{a},
\qquad
\crmat{a}^{2k+2} = (-1)^k\crmat{a}^2,
\qquad k \geq 0.
\end{equation}
Using these identities in the power-series expansion of the matrix
exponential gives
\begin{align}
\exp\left(\theta\crmat{a}\right)
&=
I
+
\sum_{k=0}^{\infty}
\frac{\theta^{2k+1}}{(2k+1)!}\crmat{a}^{2k+1}
+
\sum_{k=0}^{\infty}
\frac{\theta^{2k+2}}{(2k+2)!}\crmat{a}^{2k+2}
\\
&=
I
+
\left(
\sum_{k=0}^{\infty}
(-1)^k\frac{\theta^{2k+1}}{(2k+1)!}
\right)\crmat{a}
+
\left(
\sum_{k=0}^{\infty}
(-1)^k\frac{\theta^{2k+2}}{(2k+2)!}
\right)\crmat{a}^2
\\
&=
I
+
\sin\theta\,\crmat{a}
+
(1-\cos\theta)\crmat{a}^2.
\end{align}
Comparing this expression with \eqref{eq:rotation_matrix}, we obtain
\begin{equation}
\label{eq:R_omega}
R(\omega)
=
\exp\left(\theta\crmat{a}\right)
=
\exp\left(\crmat{\omega}\right).
\end{equation}
For $\omega=0$, it is defined by continuity as
$R(0)=I$.
The set of $3\times 3$ skew-symmetric matrices forms the Lie algebra
\begin{equation}
\mathfrak{so}(3)
=
\left\{
A\in\RR^{3\times 3}
:
A\trans=-A
\right\},
\end{equation}
which is the tangent space of $\mathrm{SO}(3)$ at the identity.
The matrix exponential defines the exponential map
\begin{equation}
\exp:
\mathfrak{so}(3)
\rightarrow
\mathrm{SO}(3),
\qquad
\crmat{\omega}
\mapsto
\exp\left(\crmat{\omega}\right).
\end{equation}
Since $\omega\mapsto\crmat{\omega}$ gives a one-to-one
correspondence between $\RR^3$ and $\mathfrak{so}(3)$,
\eqref{eq:R_omega} expresses the rotation-vector parameterization
of $\mathrm{SO}(3)$ through this exponential map.

\section{Derivative of the Exponential Map} 
\label{app:so3_derivative}
\begin{lemma}
\label{lem:so3_exp_derivative}
Let $R(\varepsilon)=\exp(\crmat{\psi(\varepsilon)})$ for a differentiable
$\psi:(-\delta,\delta)\to\RR^3$.
Then
\begin{equation}
\label{eq:so3_exp_derivative}
    R'(\varepsilon)
    =
    R(\varepsilon)
    \crmat{
        J_r(\psi(\varepsilon))
        \psi'(\varepsilon)
    },
\end{equation}
where $J_r(\psi(\varepsilon))$ is the right Jacobian of
$\mathrm{SO}(3)$ \cite[p.~40]{chirikjian2011stochastic2}.
\end{lemma}

\begin{proof}
The right Jacobian of $\mathrm{SO}(3)$ satisfies the first-order
approximation
\begin{equation}
\label{eq:so3_right_jacobian}
    \exp\left(\crmat{\theta+\delta\theta}\right)
    =
    \exp\left(\crmat{\theta}\right)
    \exp\left(
        \crmat{J_r(\theta)\delta\theta}
    \right)
    +
    o(\norm{\delta\theta}),
\end{equation}
which relates an additive perturbation in the rotation vector to a
multiplicative perturbation  from the right
\cite{10.1109/TRO.2016.2597321}.
For sufficiently small $h$,
    $\psi(\varepsilon+h)
    =
    \psi(\varepsilon)
    +
    h\psi'(\varepsilon)
    +
    o(h)$.
Applying \eqref{eq:so3_right_jacobian} with
$\theta=\psi(\varepsilon)$ and
$\delta\theta=h\psi'(\varepsilon)$
gives
\begin{equation}
    R(\varepsilon+h)
    =
    R(\varepsilon)
    \exp\left(
        h\crmat{
            J_r(\psi(\varepsilon))
            \psi'(\varepsilon)
        }
    \right)
    +
    o(h).
\end{equation}
Using
$\exp(hA)=I+hA+o(h)$,
we obtain
\begin{align}
    \left[R(\varepsilon+h) -
    R(\varepsilon)\right] / h
    &=
    R(\varepsilon)
    \crmat{
        J_r(\psi(\varepsilon))
        \psi'(\varepsilon)
    }
    +
    o(h)/h.
\end{align}
Taking the limit as $h\to0$ yields
\eqref{eq:so3_exp_derivative}.
\end{proof}

\section{Givens Update of QR Factorization}
\label{app:givens_update}
We describe the Givens update used to compute the triangular
factor $\widehat R$ for the damped LS problem. Since the update
can be performed independently for each 3D point, we consider a single
point block. Let
\begin{equation}
R_j
=
\begin{bmatrix}
r_{11} & r_{12} & r_{13}\\
0      & r_{22} & r_{23}\\
0      & 0      & r_{33}
\end{bmatrix},
\qquad
\sqrt{\lambda}D_{p,j}^{1/2}
=
\begin{bmatrix}
d_1 & 0 & 0\\
0 & d_2 & 0\\
0 & 0 & d_3
\end{bmatrix},
\end{equation}
where
$d_k=\sqrt{\lambda[D_{p,j}]_{kk}}$,
for $k=1,2,3$.
The updated triangular factor $\widehat R_j$ is obtained by triangularizing
the $6\times3$ matrix
\begin{equation}
C_j
=
\begin{bmatrix}
R_j\\
\sqrt{\lambda}D_{p,j}^{1/2}
\end{bmatrix}
=
\begin{bmatrix}
r_{11} & r_{12} & r_{13}\\
0      & r_{22} & r_{23}\\
0      & 0      & r_{33}\\
d_1    & 0      & 0\\
0      & d_2    & 0\\
0      & 0      & d_3
\end{bmatrix}.
\label{eq:givens_Cj}
\end{equation}
For scalars $a$ and $b$, a Givens rotation can be chosen such that
\begin{equation}
\begin{bmatrix}
c & s\\
-s & c
\end{bmatrix}
\begin{bmatrix}
a\\
b
\end{bmatrix}
=
\begin{bmatrix}
\rho\\
0
\end{bmatrix},
\qquad
\rho=\sqrt{a^2+b^2},
\qquad
c=\frac{a}{\rho},
\qquad
s=\frac{b}{\rho}.
\label{eq:givens_rotation}
\end{equation}
Applying such rotations from the left to \eqref{eq:givens_Cj}, column by
column, eliminates all entries below the leading $3\times3$ triangular
block.
In the first column, only the entry $(4,1)$ needs to be eliminated.
A rotation acting on rows $1$ and $4$ gives
\begin{equation}
\begin{bmatrix}
r_{11}\\
d_1
\end{bmatrix}
\longrightarrow
\begin{bmatrix}
\sqrt{r_{11}^2+d_1^2}\\
0
\end{bmatrix}.
\end{equation}
This rotation also modifies the entries in columns $2$ and $3$ of these
rows and may therefore introduce nonzeros at positions $(4,2)$
and $(4,3)$.
The second column consequently contains at most two entries below the
diagonal, at positions $(4,2)$ and $(5,2)$. These entries are eliminated
by two successive Givens rotations acting on rows $(2,4)$ and $(2,5)$,
respectively. These rotations may in turn introduce or modify entries
below the diagonal in the third column.
Finally, the third column contains at most three entries below the
diagonal, at positions $(4,3)$, $(5,3)$, and $(6,3)$. Three successive
Givens rotations acting on rows $(3,4)$, $(3,5)$, and $(3,6)$ eliminate
these entries. Thus, at most
$6$ Givens rotations are required for each block.

Let $G_j\trans$ denote the product of the corresponding orthogonal
transformations. The resulting factorization is
\begin{equation}
G_j\trans C_j
=
G_j\trans
\begin{bmatrix}
R_j\\
\sqrt{\lambda}D_{p,j}^{1/2}
\end{bmatrix}
=
\begin{bmatrix}
\widehat R_j\\
0
\end{bmatrix},
\label{eq:givens_block_update}
\end{equation}
where $\widehat R_j\in\RR^{3\times3}$ is upper triangular. Since $G_j$ is
orthogonal,
$
\widehat R_j\trans\widehat R_j
=
C_j\trans C_j
=
R_j\trans R_j+\lambda D_{p,j}$.
Hence, the Givens update produces the same triangular factor characterized
by \eqref{eq:Rhat_update}, without explicitly forming $R_j\trans R_j$.
Since the blocks are independent, the global factor
$\widehat R$ is obtained by applying this procedure independently to all
points, i.e.,
$\widehat R
=
\operatorname{diag}
\left(
\widehat R_1,\ldots,\widehat R_{n_p}
\right)$.

\bibliographystyle{siamplain}
\bibliography{ref}
\end{document}